\documentclass{aims}
\usepackage{tabularx}
\usepackage{array}
\usepackage{algorithm}
\usepackage{tcolorbox}
\usepackage{algpseudocode}
\usepackage{float}
\usepackage{array}
\usepackage{booktabs}
\usepackage{graphicx}
\usepackage{multirow}
\usepackage{pgfplots}
\usepackage{subcaption}
\usepackage{framed}
\usepackage{appendix}
\usepackage{epstopdf} %
\usepackage{matlab-prettifier}
\usepackage{enumitem}
\usepackage{cite}
\usepackage{microtype}
\usepackage{tabularx}
\newcounter{boxctr}

\setlist[itemize]{noitemsep}
\pgfplotsset{compat=1.16}

\lstdefinestyle{mymatlab}{
    style=Matlab-editor,
    basicstyle=\small\ttfamily,
    numberstyle=\tiny\ttfamily,
    frame=single,
    numbers=left
}

\newtheorem{theorem}{Theorem}[section]
\newtheorem{remark}[theorem]{Remark}
\newtheorem{lemma}[theorem]{Lemma}

\newtheorem{definition}[theorem]{Definition}
\newtheorem{assumption}[theorem]{Assumption}

\def\typeofarticle{Theory article}
\def\currentvolume{19}
\def\currentissue{1}
\def\currentyear{2027}

\def\ppages{xxx--xxx}
\def\DOI{10.3934/cam.20270xx}
\def\Received{22 June 2026}
\def\Revised{10 October 2026}
\def\Accepted{01 December 2026}
\def\Published{xx January 2027}
\begin{document}
\raggedbottom

\title{A high-order method for Caputo fractional differential equations}
\author{Marius-F. Danca\corrauth}
\shortauthors{the Author}
\address{STAR-UBB Institute, Babes-Bolyai University, Cluj-Napoca 400084, Romania}
\corraddr{Email: Marius.Danca@ubbcluj.ro; ~m.f.danca@gmail.com.}

\begin{abstract}
This work introduces an implicit quadratic Lagrange-interpolation method for Caputo fractional differential equations. Starting from the Volterra integral formulation, the method employs backward quadratic Lagrange interpolation to construct a full-memory assembled discretization.
Under the stated smooth-data assumptions, the quadratic assembled
contribution is third-order accurate on uniform meshes, whereas the
linear startup treatment yields the generic global maximum-norm order
\(2+\alpha\), \(0<\alpha<1\), for the complete implementation.
The proposed scheme was compared with the classical fractional Adams--Bashforth--Moulton predictor--corrector scheme. Numerical experiments confirmed the theoretical results and illustrated the practical performance of the proposed approach. Pseudocode for the complete implementation is provided, while the two executable MATLAB codes (for commensurate and non-commensurate fractional-order differential equations, respectively) are available through the MathWorks MATLAB Central File Exchange.\end{abstract}

\maketitle
\begin{center}
\emph{Dedicated to the memory of Professor Tiberiu Colosi}
\end{center}

\section{Introduction}

The construction of accurate and efficient numerical methods for fractional
differential equations (FDEs) remains an active research topic because of the weak regularity of solutions
and nonlocal memory
effects \cite{pod,liz,car,cinci5}. A rigorous analytical framework for many
fractional predictor--corrector methods is provided by the fractional linear
multistep schemes introduced by Lubich \cite{patru4,lub},
while more recent implicit--explicit and high-order strategies for
nonlinear fractional differential equations and time-fractional
evolution problems have been investigated in \cite{opt8,zu,noua9,zece10,unspe11}. Adams-type predictor--corrector constructions have also continued to
be developed in generalized fractional settings, including quantum
and tempered quantum fractional differential equations
\cite{Chablaoui2025,SadekAlgefary2025}.

A fundamental difficulty in the numerical treatment of Caputo-type equations is
the singular behavior of the exact solution near the initial time
\cite{cinci5,sase6}. Even when the right-hand side \(f\) is smooth, the exact
solution typically has limited regularity at \(t=0\), and this often prevents
high-order methods from achieving their formal order on uniform meshes.

For this reason, graded meshes, startup corrections, and related
techniques have been widely studied; see, for example,
\cite{sapte7,sty,raj,liu2018,zhangyang2025}. Recent numerical developments
for nonlinear fractional and nonlocal evolution problems also include
time--space two-grid strategies \cite{yang2026}.

Structure-preserving discretizations for fractional subdiffusion
equations have also received considerable attention, particularly with
respect to positivity and discrete maximum principles on general or
distorted meshes \cite{yang2022positivity,yang2024dmp}.

Higher-order extensions of fractional predictor--corrector and
product-integration methods have also been investigated.
In particular, quadratic interpolation has been used to construct
third-order predictor--corrector schemes for Caputo fractional
differential equations \cite{NguyenJang2017}, including formulations
on graded meshes designed to account for the weak initial singularity
\cite{SuZhou2022}. High-accuracy product-integration schemes derived
from the equivalent Volterra formulation have also been developed for
nonlinear fractional ordinary differential equations
\cite{ZhaoLiXu2019}.

The present method should be distinguished from these earlier
quadratic constructions. Quadratic interpolation itself is not the novel ingredient of the proposed approach. Rather, the method uses
backward quadratic Lagrange interpolation on the post-startup
subintervals and assembles the resulting contributions into a
full-memory implicit Volterra discretization, with the first interval
treated separately by a linear startup rule. The contribution of the
present work therefore lies in this specific assembled formulation
and in the convergence analysis of the complete startup-included
scheme, rather than in the use of quadratic interpolation per se.

In this work, we study an assembled implicit quadratic
product-integration method for Caputo fractional differential equations, based on Lagrange interpolation at the last step (LIL) and derived from the Volterra integral
formulation of the Caputo problem \cite{brun}. For brevity, this method will
also be referred to as the quadratic LIL method when no ambiguity arises. In
the quadratic case, it leads to a full-memory \emph{assembled}
product-integration discretization.

A key point of the present paper is the distinction between the
third-order quadratic assembled contribution and the convergence order
of the complete startup-included implementation. Under the stated smooth-data assumptions, in particular,
\(g(t)=f(t,y(t))\in C^3[0,T]\), the quadratic assembled contribution
is of order \(O(h^3)\), whereas the linear startup treatment yields the
generic global maximum-norm order \(2+\alpha\), \(0<\alpha<1\), for
the complete LIL implementation.

We also compare the method with the classical fractional Adams--Bashforth--Moulton (ABM) predictor--corrector
scheme \cite{unu1,doi2,trei3}.

Like other discretizations derived from the Volterra formulation of Caputo
equations, the LIL method has full memory: each new approximation depends on all
previous time levels through the accumulated history term. This feature is
essential for faithfully reproducing the nonlocal dynamics that characterize
fractional differential equations.

\begin{remark}
Throughout the paper, the quadratic LIL method refers to the
\emph{implicit assembled quadratic LIL corrector}
\[
y_{n+1}
=
y_0+\frac{h^\alpha}{\Gamma(\alpha)}
\sum_{\ell=0}^{n+1}
\omega_{n+1,\ell}\,f(t_\ell,y_\ell),
\]
or, equivalently,
\[
y_{n+1}
=
y_0+\frac{h^\alpha}{\Gamma(\alpha)}
\left[
\omega_{n+1,n+1}\,f(t_{n+1},y_{n+1})
+
\sum_{\ell=0}^{n}
\omega_{n+1,\ell}\,f(t_\ell,y_\ell)
\right],
\]
where the coefficients $\omega_{n+1,\ell}$ are the complete assembled
weights obtained from the startup and backward quadratic subinterval
contributions in the Volterra integral formulation; their explicit
construction is given in Section~\ref{sec:assembled_weights}.

The nonlinear equation for \(y_{n+1}\) is solved by fixed-point
iteration. The fractional Adams--Bashforth predictor is used only as
an initial guess for this iteration and does not replace the implicit
future value \(y_{n+1}\) in the final corrector.
\end{remark}
Throughout the paper, the term \emph{assembled implicit quadratic LIL method}
denotes the implicit quadratic scheme obtained by assembling the startup and
backward quadratic subinterval contributions in the Volterra formulation. When
no ambiguity arises, we also use the shorter expression \emph{quadratic LIL
method}.

The paper is organized as follows. Section~2 introduces the Caputo
model and the equivalent Volterra formulation, and derives and analyzes
the implicit LIL scheme on uniform meshes. Section~3 compares the LIL scheme with the fractional Adams--Bashforth--Moulton (ABM)
predict--evaluate--correct--evaluate (PECE) method. Section~4
presents the numerical experiments. Finally,
\hyperref[app:LIL]{Appendix A} provides pseudocode for the complete
startup-included implicit quadratic LIL algorithm, together with
implementation details and the calling sequences of the accompanying
MATLAB solvers.

\section{Fractional implicit LIL method}

We first introduce the Volterra formulation and the common predictor,
and then derive the LIL corrector for a general backward Lagrange
interpolation degree \(m\geq 2\). We subsequently specialize the
construction to the quadratic case \(m=2\), which is the method
analyzed and implemented in the remainder of the paper.

\subsection{Volterra integral formulation}

Consider the Caputo fractional differential equation
\begin{equation}
{}^C D_t^\alpha y(t)=f(t,y(t)),
\qquad 0<\alpha<1,
\qquad y(0)=y_0,
\label{eq:caputo}
\end{equation}
on the interval \([0,T]\), where
\[
{}^C D_t^\alpha y(t)
=
\frac{1}{\Gamma(1-\alpha)}
\int_0^t (t-s)^{-\alpha} y'(s)\,ds
\]
is the Caputo derivative of order \(\alpha\).

\begin{remark}
The theoretical analysis developed below is restricted to the scalar
problem, \(y(t)\in\mathbb{R}\).

\noindent The MATLAB implementation, whose algorithmic structure is summarized in pseudocode in \hyperref[app:LIL]{Appendix A}, also supports vector-valued problems,
\(y(t)\in\mathbb{R}^d\), but the convergence results established in the
present work are proved only for the scalar case.

Although the analysis is presented for the interval \([0,T]\), the same
construction extends in a straightforward way to a general interval
\([t_0,T]\) by replacing \(0\) with \(t_0\) in the Caputo derivative, the
Volterra formulation, and the mesh definition. In that case, the weak
regularity assumptions are interpreted relative to the initial time
\(t_0\), that is, in terms of powers of \(t-t_0\).
\end{remark}

We assume that \(f:[0,T]\times\mathbb{R}\to\mathbb{R}\) is continuous
and satisfies a Lipschitz condition in its second argument:
\[
|f(t,u)-f(t,v)|
\leq
L|u-v|,
\qquad
\forall\,t\in[0,T],\quad u,v\in\mathbb{R}.
\]

Equation \eqref{eq:caputo} is equivalent to the Volterra integral equation
\begin{equation*}
y(t)=y_0+\frac{1}{\Gamma(\alpha)}
\int_0^t (t-s)^{\alpha-1} f(s,y(s))\,ds,
\label{eq:volterra}
\end{equation*}
which forms the basis for the numerical discretization; see, for example,
\cite{brun}.

We introduce the uniform grid
\[
t_n=nh,\qquad h=\frac{T}{N},\qquad n=0,1,\dots,N.
\]

\subsection{Derivation of the predictor}

The exact solution at \(t_{n+1}\) satisfies
\begin{equation*}
y(t_{n+1})
=
y_0+\frac{1}{\Gamma(\alpha)}
\int_0^{t_{n+1}} (t_{n+1}-s)^{\alpha-1} f(s,y(s))\,ds.
\label{eq:volterra_step}
\end{equation*}
To obtain an explicit predictor, we approximate \(f(s,y(s))\) on each interval
\([t_k,t_{k+1}]\) by the constant value \(f(t_k,y_k)\). This gives
\[
y_{n+1}^{(p)}
=
y_0+\frac{1}{\Gamma(\alpha)}
\sum_{k=0}^{n}
f(t_k,y_k)
\int_{t_k}^{t_{k+1}} (t_{n+1}-s)^{\alpha-1}\,ds.
\]
Since
\[
\int_{t_k}^{t_{k+1}} (t_{n+1}-s)^{\alpha-1}\,ds
=
\frac{h^\alpha}{\alpha}
\Bigl[(n+1-k)^\alpha-(n-k)^\alpha\Bigr],
\]
we define
\[
b_j^{(\alpha)}=(j+1)^\alpha-j^\alpha,
\qquad j\ge0,
\]
and obtain the predictor formula, namely, the classical fractional
Adams--Bashforth predictor \cite{unu1,doi2}, which will be used in the LIL method
\begin{equation}
y_{n+1}^{(p)}
=
y_0+\frac{h^\alpha}{\Gamma(\alpha+1)}
\sum_{k=0}^{n} b_{n-k}^{(\alpha)} f(t_k,y_k).
\label{eq:predictor}
\end{equation}

\subsection{Derivation of the corrector for general interpolation degree \(m\)}

Let
\[
g(s):=f(s,y(s)).
\]
For \(k\geq m-1\), on the subinterval \([t_k,t_{k+1}]\), we approximate
\(g(s)\) by the $m$th-degree degree backward Lagrange interpolating polynomial
based on the \(m+1\) most recent backward nodes

\[
t_{k+1},t_k,t_{k-1},\ldots,t_{k+1-m}.
\]
The first \(m-1\) subintervals,
\[
[t_0,t_1],\ldots,[t_{m-2},t_{m-1}],
\]
must be treated separately by appropriate startup formulas, since the
complete backward stencil is not yet available there.

\noindent Thus,
\begin{equation}
g(s)\approx P_{k,m}(s):=
\sum_{r=0}^{m} g(t_{k+1-r})\,L_r^{(m)}(s),
\qquad s\in[t_k,t_{k+1}],
\label{eq:Pk_backward}
\end{equation}
where the backward Lagrange basis polynomials are
\begin{equation*}
L_r^{(m)}(s)
=
\prod_{\substack{q=0\\ q\neq r}}^{m}
\frac{s-t_{k+1-q}}
     {t_{k+1-r}-t_{k+1-q}},
\qquad r=0,1,\dots,m.
\end{equation*}

Because the mesh is uniform, \(t_n=nh\), it is convenient to introduce
the local variable
\[
s=t_{k+1}-\theta h.
\]
We define the corresponding basis functions in the local variable by
\[
\mathcal L_r^{(m)}(\theta)
:=
L_r^{(m)}(t_{k+1}-\theta h)
=
\prod_{\substack{q=0\\q\ne r}}^{m}
\frac{\theta-q}{r-q},
\qquad r=0,1,\ldots,m.
\]
Thus, \eqref{eq:Pk_backward} becomes
\begin{equation}
g(t_{k+1}-\theta h)
\approx
\sum_{r=0}^{m}
g(t_{k+1-r})\mathcal L_r^{(m)}(\theta),
\label{eq:backward_basis_theta}
\end{equation}
where
\[
\mathcal L_r^{(m)}(\theta)
=
\prod_{\substack{q=0\\q\ne r}}^{m}
\frac{\theta-q}{r-q},
\qquad r=0,1,\ldots,m.
\]
Here, $\mathcal L_r^{(m)}(\theta)$, $r=0,\ldots,m$, are the
degree-$m$ Lagrange basis polynomials associated with the backward
interpolation nodes $\theta=0,1,\ldots,m$. They satisfy
\[
\mathcal L_r^{(m)}(q)=\delta_{rq},
\qquad r,q=0,\ldots,m,
\]
where $\delta_{rq}$ denotes the Kronecker delta. Thus, the node $\theta=r$ corresponds to the physical time
$t_{k+1-r}$.

Now consider the Volterra integral term in the fractional differential
equation, which after discretization takes the form
\[
\frac{1}{\Gamma(\alpha)}
\int_0^{t_{n+1}}
(t_{n+1}-s)^{\alpha-1}g(s)\,ds
=
\frac{1}{\Gamma(\alpha)}
\sum_{k=0}^{n}
\int_{t_k}^{t_{k+1}}
(t_{n+1}-s)^{\alpha-1}g(s)\,ds.
\]
For the subintervals \([t_k,t_{k+1}]\) with \(k\geq m-1\), we
substitute approximation \eqref{eq:backward_basis_theta}. The first
\(m-1\) subintervals are excluded from the following general
backward-interpolation derivation and are supplied separately by startup
formulas.

\indent For a given subinterval, the evaluation point \(t_{n+1}\) lies to the
right of the interval, so it is convenient to express \(t_{n+1}-s\)
in terms of the local variable. Let
\[
t_{n+1}-t_{k+1}=(n-k)h.
\]
Then
\[
t_{n+1}-s
=
t_{n+1}-(t_{k+1}-\theta h)
=
(n-k)h+\theta h
=
h(n-k+\theta).
\]
Thus, the contribution from the \(k\)-th subinterval is
\begin{align*}
I_k
&:=
\frac{1}{\Gamma(\alpha)}
\int_{t_k}^{t_{k+1}}
(t_{n+1}-s)^{\alpha-1}g(s)\,ds
\\
&\approx
\frac{1}{\Gamma(\alpha)}
\int_0^1
\bigl(h(n-k+\theta)\bigr)^{\alpha-1}
\sum_{r=0}^{m}
g(t_{k+1-r})\,
\mathcal L_r^{(m)}(\theta)\,
h\,d\theta
\\
&=
\frac{h^\alpha}{\Gamma(\alpha)}
\sum_{r=0}^{m}
g(t_{k+1-r})
\int_0^1
(n-k+\theta)^{\alpha-1}
\mathcal L_r^{(m)}(\theta)\,d\theta.
\end{align*}
Define the elementary weights
\[
\omega_r^{(m)}(\nu)
:=
\int_0^1
(\nu+\theta)^{\alpha-1}
\mathcal L_r^{(m)}(\theta)\,d\theta,
\qquad
\nu=n-k,
\]
where \(\nu\) is a nonnegative integer representing the number of steps
between the right endpoint of the subinterval and the current time
\(t_{n+1}\). Then the contribution becomes
\[
I_k
\approx
\frac{h^\alpha}{\Gamma(\alpha)}
\sum_{r=0}^{m}
g(t_{k+1-r})\,
\omega_r^{(m)}(n-k).
\]
Summing over all subintervals for which the complete degree-\(m\)
backward stencil is available, namely, \(k=m-1,\ldots,n\), gives

\[
\frac{1}{\Gamma(\alpha)}
\sum_{k=m-1}^{n}
\int_{t_k}^{t_{k+1}}
(t_{n+1}-s)^{\alpha-1}g(s)\,ds
\approx
\frac{h^\alpha}{\Gamma(\alpha)}
\sum_{k=m-1}^{n}
\sum_{r=0}^{m}
g(t_{k+1-r})\,
\omega_r^{(m)}(n-k).
\]
We now re-index the double sum to collect all terms multiplying each
\(g(t_j)\). Let
\[
j=k+1-r.
\]
For fixed \(k\) and \(r\), the index \(j\) runs over values such that
the node \(t_j\) lies in the stencil of the \(k\)-th subinterval. The
admissible pairs satisfy
\[
k+1-m\leq j\leq k+1.
\]
Since \(r=k+1-j\), the contribution to \(g(t_j)\) from subinterval
\(k\) is
\[
\omega_{k+1-j}^{(m)}(n-k).
\]

The preceding construction determines the contribution of the
degree-\(m\) backward-interpolation part of the history. To obtain a
complete method for arbitrary \(m\geq2\), the contributions generated
by the startup formulas on the first \(m-1\) subintervals must also be
included in the assembly.

If appropriate startup formulas are supplied on the first \(m-1\)
subintervals, their contributions can be included together with the
initial-condition term from the fractional integral formulation. The
resulting complete assembled implicit corrector can then be written in
the form

\begin{equation}
y_{n+1}
=
y_0+
\frac{h^\alpha}{\Gamma(\alpha)}
\sum_{\ell=0}^{n+1}
\omega_{n+1,\ell}
f(t_\ell,y_\ell),
\label{eq:implicit_corrector_general}
\end{equation}
where \(\omega_{n+1,\ell}\) denotes the complete assembled weight
associated with node \(t_\ell\) at time level \(t_{n+1}\).
This quantity is distinct from the elementary subinterval weight
\(\omega_r^{(m)}(\nu)\) defined above. In general,
\(\omega_{n+1,\ell}\) includes both the contributions generated by the
degree-\(m\) backward interpolation and those arising from the startup
formulas. Therefore, no dependence on the lag alone is assumed for the
complete assembled weights.

The coefficient multiplying the newest value
\(f(t_{n+1},y_{n+1})\) makes the corrector implicit. In practice, the
nonlinear equation is solved by fixed-point iteration, using the
predictor value as the initial guess.

\subsection{Implicit quadratic LIL method (\(m=2\))}

Having introduced the general LIL construction for interpolation
degree \(m\geq 2\), we now specialize to the quadratic case \(m=2\).
This is the specific LIL scheme considered in the subsequent analysis,
implementation, and numerical experiments.

Equations~\eqref{eq:predictor} and \eqref{eq:implicit_corrector_general} describe the general predictor and assembled
corrector structure, provided that appropriate startup formulas are
supplied on the first \(m-1\) subintervals. For \(m=2\), only the
first interval requires a startup formula, and the assembled corrector
can be described more explicitly and implemented directly.

\subsubsection{Quadratic backward Lagrange interpolant}

For \(m=2\), only the first interval \([t_0,t_1]\) requires a
startup formula; in the implementation considered here, it is treated
by the linear interpolation specified below.

For notational simplicity, we retain the shorthand
\[
g(t)=f(t,y(t)),
\]
introduced in Section~2.3.

\noindent The approximation on \([t_k,t_{k+1}]\), \(k\geq 1\), uses the nodes
\[
t_{k+1},\qquad t_k,\qquad t_{k-1},
\]
and the quadratic backward Lagrange interpolant is
\[
P_{k,2}(s)
=
g(t_{k+1})\mathcal{L}^{(2)}_0(s)
+
g(t_k)\mathcal{L}^{(2)}_1(s)
+
g(t_{k-1})\mathcal{L}^{(2)}_2(s).
\]
With the local variable
\[
s=t_{k+1}-\theta h,
\qquad 0\leq\theta\leq1,
\]
the quadratic backward Lagrange basis functions are
\[
\mathcal{L}^{(2)}_0(\theta)
=
\frac{(\theta-1)(\theta-2)}{2},
\qquad
\mathcal{L}^{(2)}_1(\theta)
=
-\theta(\theta-2),
\qquad
\mathcal{L}^{(2)}_2(\theta)
=
\frac{\theta(\theta-1)}{2}.
\]
Hence,
\[
g(t_{k+1}-\theta h)
\approx
g(t_{k+1})\mathcal{L}^{(2)}_0(\theta)
+
g(t_k)\mathcal{L}^{(2)}_1(\theta)
+
g(t_{k-1})\mathcal{L}^{(2)}_2(\theta),
\qquad k\geq1.
\]

\subsubsection{Implicit quadratic LIL corrector}

The general assembled corrector derived in Section~2.3 has the same
compact form for any interpolation degree \(m\geq 2\), with the
dependence on \(m\) contained in the assembled weights. Specializing
to the quadratic case \(m=2\), the corrector therefore takes the form
\[
y_{n+1}
=
y_0
+
\frac{h^\alpha}{\Gamma(\alpha)}
\sum_{\ell=0}^{n+1}
\omega_{n+1,\ell}
f(t_\ell,y_\ell),
\]
where \(\omega_{n+1,\ell}\) denotes the assembled coefficient
associated with the node \(t_\ell\).
Equivalently, separating the newest value,
\[
y_{n+1}
=
y_0
+
\frac{h^\alpha}{\Gamma(\alpha)}
\left[
\omega_{n+1,n+1}
f(t_{n+1},y_{n+1})
+
\sum_{\ell=0}^{n}
\omega_{n+1,\ell}
f(t_\ell,y_\ell)
\right].
\]
The coefficients \(\omega_{n+1,\ell}\) are obtained by summing the
contributions of all subintervals in which the value
\(f(t_\ell,y_\ell)\) appears through the local interpolation formula.
More precisely, consider the subinterval contribution
\[
\int_{t_k}^{t_{k+1}}
(t_{n+1}-s)^{\alpha-1}f(s,y(s))\,ds.
\]
\indent For \(k\geq1\), using the backward quadratic interpolant through
\(t_{k+1}\), \(t_k\), and \(t_{k-1}\), one obtains contributions to
the coefficients associated with
\(\ell=k+1\), \(\ell=k\), and \(\ell=k-1\).
The final coefficient \(\omega_{n+1,\ell}\) is obtained by summing
the quadratic contributions over \(k=1,\ldots,n\), together with the
separate linear startup contribution from \(k=0\).

\noindent For \(k\geq1\), it is convenient to use the equivalent local
coordinate
\[
s=t_k+\xi h,
\qquad 0\leq\xi\leq1.
\]
Since \(\xi=1-\theta\), the quadratic basis functions introduced
above can equivalently be written as
\[
L_+(\xi)
=
\mathcal L_0^{(2)}(1-\xi),
\qquad
L_0(\xi)
=
\mathcal L_1^{(2)}(1-\xi),
\qquad
L_-(\xi)
=
\mathcal L_2^{(2)}(1-\xi).
\]
Thus, the backward quadratic interpolant on
\([t_k,t_{k+1}]\) takes the form
\[
f(s,y(s))
\approx
f_{k+1}L_+(\xi)
+
f_kL_0(\xi)
+
f_{k-1}L_-(\xi),
\]
where
\[
f_k:=f(t_k,y_k)
\]
and
\[
L_+(\xi)=\frac{\xi(\xi+1)}{2},
\qquad
L_0(\xi)=1-\xi^2,
\qquad
L_-(\xi)=\frac{\xi(\xi-1)}{2}.
\]

Hence, the interval \([t_k,t_{k+1}]\) contributes
\[
I_+^{(j)}
=
\int_0^1
(j+1-\xi)^{\alpha-1}L_+(\xi)\,d\xi,
\]
\[
I_0^{(j)}
=
\int_0^1
(j+1-\xi)^{\alpha-1}L_0(\xi)\,d\xi,
\]
and
\[
I_-^{(j)}
=
\int_0^1
(j+1-\xi)^{\alpha-1}L_-(\xi)\,d\xi,
\]
with
\[
j=n-k,
\]
to the coefficients of \(f_{k+1}\), \(f_k\), and \(f_{k-1}\),
respectively.

The assembled coefficient \(\omega_{n+1,\ell}\) is obtained by
summing all interval contributions associated with the node
\(t_\ell\), together with the startup contribution from the first
interval \([t_0,t_1]\).

\begin{remark}
In the present work, the first interval \([t_0,t_1]\) is treated by a startup
linear interpolation, while the remaining intervals use backward quadratic
interpolation. Accordingly, the coefficients \(\omega_{n+1,\ell}\) are
assembled weights generated from the Volterra integral formulation by combining
the local subinterval contributions. The startup contribution is included both in the practical scheme and
in the convergence analysis below, where it is estimated separately
from the quadratic assembled contribution before the two components
are combined in the analysis of the complete method.
\end{remark}

Since the predictor does not depend on the interpolation degree, the
same fractional Adams--Bashforth predictor is used as an initial guess
for the fixed-point solution of the implicit corrector. The complete
quadratic LIL step is summarized below.
\begin{tcolorbox}[
    colback=white,
    colframe=black,
    boxrule=0.6pt,
    arc=0pt,
    left=6pt,
    right=6pt,
    top=6pt,
    bottom=6pt
]

\textbf{Box 1. LIL Scheme}

\medskip
\textbf{Predictor}
\begin{equation}
y_{n+1}^{(p)}
=
y_0+
\frac{h^\alpha}{\Gamma(\alpha+1)}
\sum_{k=0}^{n}
b_{n-k}^{(\alpha)}f_k,
\qquad
b_j^{(\alpha)}
=
(j+1)^\alpha-j^\alpha
\label{eq:box_predictor}
\end{equation}

\textbf{Implicit corrector}
\begin{equation}
y_{n+1}
=
y_0+
\frac{h^\alpha}{\Gamma(\alpha)}
\left[
\omega_{n+1,n+1}f(t_{n+1},y_{n+1})
+
\sum_{\ell=0}^{n}
\omega_{n+1,\ell}f(t_\ell,y_\ell)
\right]
\label{eq:box_corrector}
\end{equation}

Here, \(\omega_{n+1,\ell}\) are the complete assembled LIL weights
obtained by summing, at node \(t_\ell\), the contributions of the
linear startup rule on \([t_0,t_1]\) and of the backward quadratic
interpolation rules on the subsequent subintervals, as defined in
Section~\ref{sec:assembled_weights}.

\end{tcolorbox}

Concluding, the quadratic LIL method is an implicit quadratic
product-integration scheme with full memory. The fractional
Adams--Bashforth predictor is used only as an initial guess for the
fixed-point solution of the implicit corrector equation.

Since the corrector is implicit, a sufficient condition for the
convergence of the fixed-point iteration follows from the Lipschitz
condition on \(f\). In particular, at time step \(t_{n+1}\), define
\[
q_{h,n}
:=
\frac{Lh^\alpha}{\Gamma(\alpha)}
|\omega_{n+1,n+1}|.
\]
Then
\[
q_{h,n}<1
\]
guarantees uniqueness of the implicit solution and convergence of the
fixed-point iteration at that step. A uniform sufficient condition for
all time steps is derived in Section~2.5.

Details of the stopping criterion and its algorithmic realization are summarized in \hyperref[app:LIL]{Appendix A}.

\begin{remark}
(i) Although the local interpolant is based on the three nodes
$t_{k+1}, t_k, t_{k-1}$ and is therefore two-step in character, the resulting
discretization is not a classical finite-step multistep method, since it
retains the full memory inherited from the Volterra formulation.

\smallskip

\noindent
(ii) The explicit assembled form and the corresponding bounds of the coefficients \(\omega_{n+1,\ell}\) in
\eqref{eq:box_corrector} are given
in Section~2.5.2, while \hyperref[app:LIL]{Appendix A} summarizes the implementation
in pseudocode form.
\end{remark}

\subsection{Analysis of the LIL method}\label{teorie}

In this section, we analyze the assembled implicit quadratic LIL
discretization obtained directly from the Volterra formulation by
piecewise integration of the backward quadratic Lagrange interpolant.
The analysis concerns the assembled-weight formulation
\eqref{eq:box_predictor}--\eqref{eq:box_corrector}.
Unless otherwise stated, the theoretical results below are formulated
for the scalar problem \(y(t)\in\mathbb{R}\). The MATLAB implementation
also accepts vector-valued problems \(y(t)\in\mathbb{R}^d\); however,
this implementation capability is not intended to extend automatically
the convergence results established here to systems.

\subsubsection{Assumptions}

To distinguish the smooth-data regime from the weakly singular case, we
use the following assumptions.

\begin{assumption}[Smooth-data setting]
\label{ass:smooth_analysis_new}
In addition to the assumptions stated in Section~2.1, assume that:
\begin{enumerate}[noitemsep,topsep=0pt]
\item[(S1)] the exact solution exists uniquely on $[0,T]$;
\item[(S2)] the composite function
\[
g(t)=f(t,y(t))
\]
belongs to $C^3[0,T]$.
\end{enumerate}
\end{assumption}

\begin{assumption}[Weak regularity]
\label{ass:weak_regularity}
Let
\[
g(t)=f(t,y(t)).
\]
We assume that \(g\) is bounded on \([0,T]\),
\[
|g(t)|\leq C_g,
\qquad
0\leq t\leq T,
\]
and that, for some \(\sigma>0\),
\[
|g^{(k)}(t)|
\leq
C_g t^{\sigma-k},
\qquad
0<t\leq T,
\qquad
k=1,2,3.
\]
\end{assumption}

\begin{remark}
Assumption~\ref{ass:weak_regularity} does not require \(g(0)=0\).
In particular, it is compatible with the typical weakly singular
behavior
\[
g(t)=g(0)+O(t^\sigma),
\qquad
t\to0^+,
\]
where \(g(0)\) may be nonzero.
\end{remark}

\begin{remark}
Assumption~\ref{ass:smooth_analysis_new}, together with the basic
conditions stated in Section~2.1, defines the smooth-data setting used
in the convergence analysis of the complete LIL scheme.
Assumption~\ref{ass:weak_regularity} describes the more general case
of an initial weak singularity, for which order reduction may occur
on uniform meshes~\cite{cinci5,sase6}.
\end{remark}

\paragraph{Notation for constants.}
Throughout the analysis, \(C,C_1,C_2,\ldots\) denote generic positive
constants independent of \(h\) and \(n\), although they may depend on
\(T\), \(\alpha\), \(L\), and regularity bounds of the exact solution.
Any additional dependence relevant to the argument will be indicated
explicitly.

\subsubsection{Explicit assembled weights and their bounds}
\label{sec:assembled_weights}

The complete assembled coefficients \(\omega_{n+1,\ell}\) are obtained
by summing the contributions generated by the local interpolation
rules. Since the first interval is treated separately by the startup
rule, the complete coefficients may depend on both the current time
level \(n+1\) and the node index \(\ell\); therefore, no pure
shift-invariant convolution structure is assumed for the complete
startup-included scheme.

We now derive explicit expressions and uniform bounds for these
assembled weights. This is particularly important because the backward
quadratic basis contains a negative component, so positivity of the
assembled weights cannot be assumed.

\noindent For \(j\geq0\), define
\[
A_q(j)
:=
\int_0^1
(j+1-\xi)^{\alpha-1}\xi^q\,d\xi,
\qquad q=0,1,2.
\]
In particular,
\begin{equation*}
A_0(j)
=
\frac{(j+1)^\alpha-j^\alpha}{\alpha}.
\label{eq:A0_weight}
\end{equation*}
The remaining two moments are
\begin{align*}
A_1(j)
&=
\frac{(j+1)\bigl[(j+1)^\alpha-j^\alpha\bigr]}{\alpha}
-
\frac{(j+1)^{\alpha+1}-j^{\alpha+1}}{\alpha+1},
\\
A_2(j)
&=
\frac{(j+1)^2\bigl[(j+1)^\alpha-j^\alpha\bigr]}{\alpha}
-
\frac{2(j+1)
\bigl[(j+1)^{\alpha+1}-j^{\alpha+1}\bigr]}
{\alpha+1}
\\
&\qquad
+
\frac{(j+1)^{\alpha+2}-j^{\alpha+2}}
{\alpha+2}.
\end{align*}

For the backward quadratic interpolation on the intervals
\([t_k,t_{k+1}]\), \(k\geq1\), the basis functions
\(L_+\), \(L_0\), and \(L_-\) introduced in Section~2.4 yield the
elementary subinterval weights
\begin{align*}
I_+^{(j)}
&=
\frac12\bigl(A_2(j)+A_1(j)\bigr),
\\
I_0^{(j)}
&=
A_0(j)-A_2(j),
\\
I_-^{(j)}
&=
\frac12\bigl(A_2(j)-A_1(j)\bigr).
\end{align*}

For the linear startup interpolation on \([t_0,t_1]\), the two
corresponding weights are
\begin{equation*}
J_0^{(j)}=A_0(j)-A_1(j),
\qquad
J_1^{(j)}=A_1(j).
\label{eq:startup_weights}
\end{equation*}
The complete assembled coefficients can now be written explicitly.
For \(n\geq2\),
\begin{align*}
\omega_{n+1,0}
&=
J_0^{(n)}+I_-^{(n-1)},
\\
\omega_{n+1,1}
&=
J_1^{(n)}
+I_0^{(n-1)}
+I_-^{(n-2)},
\end{align*}
while, for \(2\leq\ell\leq n-1\),
\begin{equation*}
\omega_{n+1,\ell}
=
I_+^{(n-\ell+1)}
+
I_0^{(n-\ell)}
+
I_-^{(n-\ell-1)}.
\label{eq:assembled_interior}
\end{equation*}
At the right endpoint, for $n\geq2$,
\begin{equation*}
\omega_{n+1,n}
=
I_+^{(1)}+I_0^{(0)},
\qquad
\omega_{n+1,n+1}
=
I_+^{(0)}.
\label{eq:assembled_right}
\end{equation*}
The first two time levels are obtained directly from the startup and
quadratic formulas and can be treated separately.

We next establish the bound required in the convergence analysis.

\begin{lemma}
\label{lem:assembled_weight_bound}
Let $0<\alpha<1$. There exists a constant $C_\alpha>0$,
independent of $n$, $\ell$, and $h$, such that
\[
|\omega_{n+1,\ell}|
\le
C_\alpha (n+2-\ell)^{\alpha-1},
\qquad
0\le \ell\le n.
\]
Moreover, the coefficient multiplying the newest value satisfies
\[
\omega_{1,1}
=
J_1^{(0)}
=
\frac{1}{\alpha(\alpha+1)}
\]
at the startup step, whereas for all $n\ge1$,
\[
\omega_{n+1,n+1}
=
I_+^{(0)}
=
\frac{\alpha+4}
{2\alpha(\alpha+1)(\alpha+2)}.
\]
In particular,
\[
\max_{n\ge0}|\omega_{n+1,n+1}|
=
\frac{1}{\alpha(\alpha+1)}.
\]
\end{lemma}

\begin{proof}
Since \(0\leq\xi\leq1\), the quadratic basis functions satisfy
\[
0\leq L_+(\xi)\leq1,
\qquad
0\leq L_0(\xi)\leq1,
\qquad
|L_-(\xi)|\leq\frac18.
\]
Similarly, the two linear startup basis functions $1-\xi$ and $\xi$
are bounded in absolute value by one on $[0,1]$. Consequently,
\[
|I_+^{(j)}|,
\ |I_0^{(j)}|,
\ |I_-^{(j)}|,
\ |J_0^{(j)}|,
\ |J_1^{(j)}|
\le A_0(j).
\]
For $j\ge1$, the concavity of $x^\alpha$, $0<\alpha<1$, gives
\[
(j+1)^\alpha-j^\alpha
\le
\alpha j^{\alpha-1},
\]
and hence
\[
A_0(j)\le j^{\alpha-1}.
\]
Since $A_0(0)=1/\alpha$, there exists a constant
$C_\alpha^{(0)}>0$ such that
\[
A_0(j)
\le
C_\alpha^{(0)}(j+1)^{\alpha-1},
\qquad j\ge0.
\]

For an interior coefficient $2\le\ell\le n-1$, the explicit formulas in Section
\ref{eq:assembled_interior} and the preceding bounds give
\[
|\omega_{n+1,\ell}|
\le
A_0(n-\ell+1)
+
A_0(n-\ell)
+
A_0(n-\ell-1).
\]
Since the three indices differ by at most two, after increasing the
constant if necessary,
\begin{equation}
\label{eq:assembled_weight_bound}
|\omega_{n+1,\ell}|
\le
C_\alpha (n+2-\ell)^{\alpha-1}.
\end{equation}
The boundary coefficients
$\omega_{n+1,0}$, $\omega_{n+1,1}$, and $\omega_{n+1,n}$
contain only a fixed number of elementary weights and satisfy the same
estimate after increasing $C_\alpha$, if necessary. The finitely many
startup cases can likewise be absorbed into the same constant. This
proves the first assertion.

It remains to determine the coefficient of the newest value. At the
startup step $n=0$, only the linear interpolation on $[t_0,t_1]$
is used, and therefore
\[
\omega_{1,1}
=
J_1^{(0)}
=
A_1(0).
\]
From the explicit formula for $A_1(j)$,
\[
A_1(0)
=
\frac{1}{\alpha(\alpha+1)},
\]
and hence
\[
\omega_{1,1}
=
\frac{1}{\alpha(\alpha+1)}.
\]

For $n\ge1$, the newest value is generated by the quadratic rule on
the last interval $[t_n,t_{n+1}]$, so that
\[
\omega_{n+1,n+1}
=
I_+^{(0)}.
\]
Using
\[
A_1(0)
=
\frac{1}{\alpha(\alpha+1)},
\qquad
A_2(0)
=
\frac{2}{\alpha(\alpha+1)(\alpha+2)},
\]
we obtain
\[
I_+^{(0)}
=
\frac12\left(A_2(0)+A_1(0)\right)
=
\frac{\alpha+4}
{2\alpha(\alpha+1)(\alpha+2)}.
\]
Finally,
\[
\frac{\alpha+4}
{2\alpha(\alpha+1)(\alpha+2)}
<
\frac{1}{\alpha(\alpha+1)},
\qquad 0<\alpha<1,
\]
because
\[
\frac{\alpha+4}{2(\alpha+2)}<1.
\]
Therefore,
\[
\max_{n\ge0}|\omega_{n+1,n+1}|
=
\frac{1}{\alpha(\alpha+1)}.
\]
\end{proof}

\begin{remark}
Lemma~\ref{lem:assembled_weight_bound} does not require positivity of
the quadratic assembled weights. In particular, the negative basis
function \(L_-\) is handled through its absolute value. Thus, the
fractional-memory estimate
\eqref{eq:assembled_weight_bound} follows directly from the explicit
assembly of the quadratic and startup contributions and is not inferred
from the positivity properties of the classical Adams--Moulton
weights.
\end{remark}

\subsubsection{Consistency residual}

\begin{definition}[Consistency residual]
\label{def:consistency_residual}
The consistency residual at \(t_{n+1}\) is defined by inserting the
exact solution values into the complete assembled numerical formula:
\begin{equation*}
R_{n+1}
:=
y(t_{n+1})-y_0
-
\frac{h^\alpha}{\Gamma(\alpha)}
\sum_{\ell=0}^{n+1}
\omega_{n+1,\ell}
f(t_\ell,y(t_\ell)).
\label{eq:consistency_residual}
\end{equation*}
For \(n\geq1\), we decompose this residual as
\[
R_{n+1}
=
R_{n+1}^{\mathrm{start}}
+
R_{n+1}^{\mathrm{quad}},
\]
where \(R_{n+1}^{\mathrm{start}}\) is the contribution associated with
the linearly interpolated startup interval \([t_0,t_1]\), while
\(R_{n+1}^{\mathrm{quad}}\) contains the contributions from the
quadratically interpolated intervals
\([t_k,t_{k+1}]\), \(k\geq1\).
\end{definition}

\subsubsection{Consistency of the quadratic assembled part}

\begin{theorem}[Consistency of the quadratic assembled part]
\label{thm:local_consistency}
Under Assumption~\ref{ass:smooth_analysis_new}, the quadratic
contribution to the consistency residual satisfies
\[
|R_{n+1}^{\mathrm{quad}}|
\leq
C_R h^3,
\qquad
n\geq1,
\]
where \(C_R>0\) is independent of \(h\) and \(n\).
\end{theorem}

\begin{proof}
Let
\[
g(t)=f(t,y(t)).
\]
Since \(g\in C^3[0,T]\), the backward quadratic interpolation error on
each interval \([t_k,t_{k+1}]\), \(k\geq1\), satisfies
\[
|g(s)-P_{k,2}(s)|
\leq
C_g h^3,
\qquad
s\in[t_k,t_{k+1}],
\]
where \(C_g\) depends on \(\|g^{(3)}\|_\infty\).

\noindent Therefore, the contribution of the quadratic intervals to the
consistency residual at \(t_{n+1}\) satisfies
\[
|R_{n+1}^{\mathrm{quad}}|
\leq
\frac{C_g h^3}{\Gamma(\alpha)}
\sum_{k=1}^{n}
\int_{t_k}^{t_{k+1}}
(t_{n+1}-s)^{\alpha-1}\,ds.
\]
Evaluating the kernel integral gives
\[
|R_{n+1}^{\mathrm{quad}}|
\leq
C_1 h^{3+\alpha}
\sum_{k=1}^{n}
\left[
(n+1-k)^\alpha-(n-k)^\alpha
\right],
\]
where
\[
C_1=\frac{C_g}{\Gamma(\alpha+1)}.
\]
The sum is telescopic, and hence
\[
|R_{n+1}^{\mathrm{quad}}|
\leq
C_1 h^{3+\alpha}n^\alpha
=
C_1 h^3(nh)^\alpha
\leq
C_1T^\alpha h^3.
\]
Thus, after absorbing \(T^\alpha\) into the constant, there exists
\(C_R>0\), independent of \(h\) and \(n\), such that
\[
|R_{n+1}^{\mathrm{quad}}|
\leq
C_Rh^3,
\qquad
n\geq1.
\]
\end{proof}

\begin{remark}
Theorem~\ref{thm:local_consistency} concerns only the contribution of
the quadratic intervals \([t_k,t_{k+1}]\), \(k\geq1\). It does not
include the first interval \([t_0,t_1]\), which is treated separately
by the linear startup rule in the implemented method.
\end{remark}

\subsubsection{Global convergence of the complete assembled scheme}

We first estimate the contribution generated by the linear startup
interpolation on \([t_0,t_1]\). This contribution is treated
separately because it determines the generic maximum-norm order of
the complete startup-included scheme.

\begin{lemma}[Discrete weakly singular Gr\"onwall inequality]
\label{lem:discrete_fractional_gronwall}
Let \(0<\alpha<1\), \(T>0\), \(t_n=nh\), and let
\(\{u_n\}_{n=1}^{N}\) be a nonnegative sequence satisfying
\begin{equation}
u_n
\leq
A_h
+
B h^\alpha
\sum_{j=1}^{n-1}
(n-j)^{\alpha-1}u_j,
\qquad
1\leq n\leq N,
\label{eq:dfg_assumption}
\end{equation}
where \(A_h\geq0\) may depend on \(h\) but is independent of \(n\),
and \(B\geq0\) is independent of \(h\) and \(n\).

Then, for sufficiently small \(h\), there exists a constant
\(C_G=C_G(\alpha,B,T)>0\), independent of \(h\), \(n\), and \(A_h\),
such that
\begin{equation*}
u_n\leq C_G A_h,
\qquad
1\leq n\leq N.
\label{eq:dfg_conclusion}
\end{equation*}
\end{lemma}

\begin{proof}
For \(m\geq1\), since \(0<\alpha<1\),
\[
\sum_{r=1}^{m} r^{\alpha-1}
\leq
1+\int_1^m x^{\alpha-1}\,dx
\leq
\frac{m^\alpha}{\alpha}.
\]
Choose \(\delta>0\) sufficiently small that
\[
\theta:=
\frac{B\delta^\alpha}{\alpha}<1.
\]
We consider \(h\leq\delta/2\) and define
\[
M:=\left\lfloor\frac{\delta}{h}\right\rfloor.
\]
Then
\[
Mh\leq\delta,
\qquad
Mh\geq\frac{\delta}{2}.
\]

Partition the index set
\(\{1,\ldots,N\}\) into consecutive blocks of at most \(M\) indices.
Since every complete block has a physical length of at least \(\delta/2\),
the number of blocks is bounded by a constant depending only on
\(T\) and \(\delta\), and is therefore independent of \(h\).

 Let \(U_q\) denote the maximum of \(u_n\) over the first \(q\)
blocks. Consider an index \(n\) in block \(q\). Splitting the sum in
\eqref{eq:dfg_assumption} into indices belonging to the current block
and those belonging to preceding blocks gives
\[
u_n
\leq
A_h
+
B h^\alpha
\sum_{\substack{j<n\\ j\text{ in preceding blocks}}}
(n-j)^{\alpha-1}u_j
+
B h^\alpha
\sum_{\substack{j<n\\ j\text{ in current block}}}
(n-j)^{\alpha-1}u_j.
\]
For the current-block contribution,
\[
B h^\alpha
\sum_{r=1}^{M}r^{\alpha-1}
\leq
\frac{B(Mh)^\alpha}{\alpha}
\leq
\frac{B\delta^\alpha}{\alpha}
=
\theta.
\]
Hence this contribution is bounded by
\[
\theta U_q.
\]
For the contribution from the preceding blocks, using
\(u_j\leq U_{q-1}\) for all indices \(j\) in those blocks, we obtain
\[
\begin{aligned}
B h^\alpha
\sum_{\substack{j<n\\ j\text{ in preceding blocks}}}
(n-j)^{\alpha-1}u_j
&\leq
B h^\alpha U_{q-1}
\sum_{\substack{j<n\\ j\text{ in preceding blocks}}}
(n-j)^{\alpha-1}
\\
&\leq
B h^\alpha U_{q-1}
\sum_{r=1}^{n-1}r^{\alpha-1}
\\
&\leq
\frac{B}{\alpha}(nh)^\alpha U_{q-1}
\\
&\leq
\frac{BT^\alpha}{\alpha}U_{q-1}.
\end{aligned}
\]
Therefore,
\[
U_q
\leq
A_h
+
D U_{q-1}
+
\theta U_q,
\qquad
D:=\frac{BT^\alpha}{\alpha},
\]
and hence
\begin{equation}
U_q
\leq
\frac{1}{1-\theta}A_h
+
\frac{D}{1-\theta}U_{q-1}.
\label{eq:block_recursion}
\end{equation}
For the first block, the same argument, without a preceding-block
contribution, gives
\[
U_1\leq\frac{A_h}{1-\theta}.
\]
Since the number of blocks is bounded independently of \(h\),
iteration of \eqref{eq:block_recursion} yields
\[
U_q\leq C_G A_h,
\]
where \(C_G\) depends only on \(\alpha\), \(B\), and \(T\), and is
independent of \(h\), \(n\), and \(A_h\).

\noindent Since every index \(1\leq n\leq N\) belongs to one of these blocks,
\[
u_n\leq C_G A_h,
\qquad
1\leq n\leq N.
\]
\end{proof}

We next estimate explicitly the contribution generated by the linear
startup interpolation on the first interval.

\begin{lemma}[Startup residual]
\label{lem:startup_residual}
Under Assumption~\ref{ass:smooth_analysis_new}, let
\(R_{n+1}^{\mathrm{start}}\) denote the contribution to the
consistency residual generated by replacing
\(g(t)=f(t,y(t))\) with its linear interpolant on the startup
interval \([t_0,t_1]=[0,h]\). Then there exists a constant
\(C_S>0\), independent of \(h\) and \(n\), such that
\begin{equation}
|R_{n+1}^{\mathrm{start}}|
\leq
C_S h^{2+\alpha}(n+1)^{\alpha-1},
\qquad n\geq0.
\label{eq:startup_residual_decay}
\end{equation}
Consequently,
\begin{equation*}
|R_{n+1}^{\mathrm{start}}|
\leq
C_S h^{2+\alpha},
\qquad n\geq0.
\label{eq:startup_residual_uniform}
\end{equation*}
\end{lemma}

\begin{proof}
Let
\[
g(t)=f(t,y(t)),
\]
and let \(P_{0,1}\) denote its linear interpolant on
\([0,h]\). By definition, the startup contribution to the consistency
residual is
\begin{equation*}
R_{n+1}^{\mathrm{start}}
=
\frac{1}{\Gamma(\alpha)}
\int_0^h
(t_{n+1}-s)^{\alpha-1}
\bigl[g(s)-P_{0,1}(s)\bigr]\,ds.
\label{eq:startup_residual_definition}
\end{equation*}
Under Assumption~\ref{ass:smooth_analysis_new}, the standard linear interpolation
remainder gives
\[
|g(s)-P_{0,1}(s)|
\leq
C\,s(h-s),
\qquad 0\leq s\leq h,
\]
where \(C>0\) is independent of \(h\). Therefore,
\[
|R_{n+1}^{\mathrm{start}}|
\leq
\frac{C}{\Gamma(\alpha)}
\int_0^h
(t_{n+1}-s)^{\alpha-1}s(h-s)\,ds.
\]

With the substitution \(s=h\xi\), \(0\leq\xi\leq1\), and
\(t_{n+1}=(n+1)h\), this becomes
\[
|R_{n+1}^{\mathrm{start}}|
\leq
\frac{C h^{2+\alpha}}{\Gamma(\alpha)}
\int_0^1
(n+1-\xi)^{\alpha-1}\xi(1-\xi)\,d\xi.
\]
For \(n\geq1\), since \(\alpha-1<0\) and
\(n\leq n+1-\xi\leq n+1\),
\[
(n+1-\xi)^{\alpha-1}
\leq n^{\alpha-1}.
\]
Hence
\[
|R_{n+1}^{\mathrm{start}}|
\leq
C_1 h^{2+\alpha}n^{\alpha-1}.
\]
Since \(n\) and \(n+1\) are comparable for \(n\geq1\), after
adjusting the constant,
\[
|R_{n+1}^{\mathrm{start}}|
\leq
C_S h^{2+\alpha}(n+1)^{\alpha-1},
\qquad n\geq1.
\]
For \(n=0\), direct evaluation yields
\[
|R_1^{\mathrm{start}}|
\leq
\frac{C h^{2+\alpha}}{\Gamma(\alpha)}
\int_0^1
(1-\xi)^{\alpha-1}\xi(1-\xi)\,d\xi
=
O(h^{2+\alpha}),
\]
so \eqref{eq:startup_residual_decay} also holds for \(n=0\), after
increasing \(C_S\) if necessary.

\noindent Finally, since \(\alpha-1<0\),
\[
(n+1)^{\alpha-1}\leq1,
\]
and therefore
\[
|R_{n+1}^{\mathrm{start}}|
\leq
C_S h^{2+\alpha},
\qquad n\geq0.
\]
\end{proof}
For the startup step $n=0$, there is no quadratic contribution, and we
set
\[
R^{\mathrm{quad}}_1:=0.
\]
Hence the decomposition
\[
R_{n+1}
=
R^{\mathrm{start}}_{n+1}
+
R^{\mathrm{quad}}_{n+1}
\]
may be used for all $n\geq0$ with this convention.

We can now combine the quadratic
consistency estimate, the startup estimate, and the assembled-weight
bound to obtain a convergence result for the complete implementation.

\begin{theorem}[Global convergence of the complete assembled scheme]
\label{thm:global_conv}
Under Assumption~\ref{ass:smooth_analysis_new}, let
\[
e_n:=y(t_n)-y_n.
\]
If $h$ is sufficiently small so that
\[
q_h:=
\frac{Lh^\alpha}{\Gamma(\alpha+2)}
\le q_*<1,
\]
then there exists a constant $C_E>0$, independent of $h$, such that
\begin{equation}
\max_{1\le n\le N}|e_n|
\le C_E h^{2+\alpha}.
\label{eq:complete_global_convergence}
\end{equation}
\end{theorem}
\begin{proof}
Inserting the exact solution into the complete assembled numerical
formula gives
\[
y(t_{n+1})
=
y_0+
\frac{h^\alpha}{\Gamma(\alpha)}
\sum_{\ell=0}^{n+1}
\omega_{n+1,\ell}
f(t_\ell,y(t_\ell))
+
R_{n+1}^{\mathrm{start}}
+
R_{n+1}^{\mathrm{quad}},
\]
where, for the startup step \(n=0\), we use the convention
\(R_1^{\mathrm{quad}}=0\).

The numerical solution satisfies
\[
y_{n+1}
=
y_0+
\frac{h^\alpha}{\Gamma(\alpha)}
\sum_{\ell=0}^{n+1}
\omega_{n+1,\ell}
f(t_\ell,y_\ell).
\]
Subtracting these relations and using the Lipschitz condition
\[
|f(t,u)-f(t,v)|
\leq
L|u-v|,
\]
we obtain
\begin{align}
|e_{n+1}|
&\leq
|R_{n+1}^{\mathrm{start}}|
+
|R_{n+1}^{\mathrm{quad}}|
\nonumber\\
&\quad+
\frac{Lh^\alpha}{\Gamma(\alpha)}
\sum_{\ell=0}^{n}
|\omega_{n+1,\ell}|\,|e_\ell|
\nonumber\\
&\quad+
\frac{Lh^\alpha}{\Gamma(\alpha)}
|\omega_{n+1,n+1}|\,|e_{n+1}|.
\label{eq:error_before_absorption}
\end{align}

By Lemma~\ref{lem:assembled_weight_bound},
\[
|\omega_{n+1,n+1}|
\leq
\frac{1}{\alpha(\alpha+1)},
\qquad n\geq0.
\]
Hence,
\[
\frac{Lh^\alpha}{\Gamma(\alpha)}
|\omega_{n+1,n+1}|
\leq
\frac{Lh^\alpha}
{\Gamma(\alpha)\alpha(\alpha+1)}
=
\frac{Lh^\alpha}{\Gamma(\alpha+2)}
=
q_h
\leq q_*<1.
\]
Therefore, the new-time contribution in
\eqref{eq:error_before_absorption} can be absorbed into the left-hand
side. Thus,
\[
|e_{n+1}|
\leq
C_1
\left(
|R_{n+1}^{\mathrm{start}}|
+
|R_{n+1}^{\mathrm{quad}}|
\right)
+
C_2h^\alpha
\sum_{\ell=0}^{n}
|\omega_{n+1,\ell}|\,|e_\ell|,
\]
where \(C_1,C_2>0\) are independent of \(h\) and \(n\).
In particular, the factor generated by the absorption is uniformly
bounded by \((1-q_*)^{-1}\).

By Lemma~\ref{lem:startup_residual},
\[
|R_{n+1}^{\mathrm{start}}|
\leq
C_S h^{2+\alpha},
\qquad n\geq0.
\]
For \(n\geq1\), Theorem~\ref{thm:local_consistency} gives
\[
|R_{n+1}^{\mathrm{quad}}|
\leq
C_Rh^3,
\]
while for \(n=0\), the same bound holds trivially because
\(R_1^{\mathrm{quad}}=0\). Therefore,
\[
|R_{n+1}^{\mathrm{quad}}|
\leq
C_Rh^3,
\qquad n\geq0.
\]

Since \(0<\alpha<1\), we have
\[
2+\alpha<3.
\]
Hence, for \(0<h\leq1\),
\[
h^3\leq h^{2+\alpha},
\]
and consequently
\[
|R_{n+1}^{\mathrm{start}}|
+
|R_{n+1}^{\mathrm{quad}}|
\leq
C_3h^{2+\alpha},
\qquad n\geq0.
\]

Using Lemma~\ref{lem:assembled_weight_bound} again,
\[
|\omega_{n+1,\ell}|
\leq
C_\alpha(n+2-\ell)^{\alpha-1},
\qquad
0\leq\ell\leq n,
\]
and we obtain
\begin{equation*}
|e_{n+1}|
\leq
C_4h^{2+\alpha}
+
C_5h^\alpha
\sum_{\ell=0}^{n}
(n+2-\ell)^{\alpha-1}|e_\ell|,
\label{eq:complete_error_relation}
\end{equation*}
where \(C_4,C_5>0\) are independent of \(h\) and \(n\).

Since \(e_0=0\), the term corresponding to \(\ell=0\) vanishes.
Moreover, since \(\alpha-1<0\),
\[
(n+2-\ell)^{\alpha-1}
\leq
(n+1-\ell)^{\alpha-1},
\qquad
1\leq\ell\leq n.
\]
Therefore,
\begin{equation}
|e_{n+1}|
\leq
C_4h^{2+\alpha}
+
C_5h^\alpha
\sum_{\ell=1}^{n}
(n+1-\ell)^{\alpha-1}|e_\ell|.
\label{eq:complete_error_gronwall}
\end{equation}

Set
\[
u_m:=|e_m|,
\qquad
A_h:=C_4h^{2+\alpha},
\qquad
B:=C_5.
\]
Writing \(m=n+1\), relation
\eqref{eq:complete_error_gronwall} becomes
\[
u_m
\leq
A_h
+
Bh^\alpha
\sum_{\ell=1}^{m-1}
(m-\ell)^{\alpha-1}u_\ell,
\qquad
1\leq m\leq N.
\]
This is precisely the form required by
Lemma~\ref{lem:discrete_fractional_gronwall}. Hence,
\[
u_m
\leq
C_G A_h
=
C_GC_4h^{2+\alpha},
\qquad
1\leq m\leq N.
\]
Therefore,
\[
|e_n|
\leq
C_GC_4h^{2+\alpha},
\qquad
1\leq n\leq N.
\]
After absorbing \(C_GC_4\) into a constant \(C_E>0\), we obtain
\[
\max_{1\leq n\leq N}|e_n|
\leq
C_Eh^{2+\alpha}.
\]
This proves \eqref{eq:complete_global_convergence}.
\end{proof}
\begin{remark}
The estimate \(O(h^{2+\alpha})\) is determined by the linear startup
contribution, whereas the quadratic assembled part contributes
\(O(h^3)\). For problems in which the leading startup error vanishes
or is unusually small, third-order behavior may nevertheless be
observed over the computed mesh range.
\end{remark}
\subsubsection{Weakly singular solutions}

Under Assumption~\ref{ass:weak_regularity}, the derivatives of
\(g\) may be singular near the initial time. In particular,
\[
|g^{(3)}(t)|
\leq
C_g t^{\sigma-3},
\qquad
0<t\leq T.
\]
Consequently, the uniform interpolation estimate used in the
smooth-data analysis is no longer available near \(t=0\).

On a quadratic interval \([t_k,t_{k+1}]\), the interpolation error
is controlled by
\[
|g(s)-P_{k,2}(s)|
\leq
C h^3
\max_{\tau\in[t_{k-1},t_{k+1}]}
|g^{(3)}(\tau)|,
\qquad
s\in[t_k,t_{k+1}],
\]
whenever the corresponding derivative bound is finite. Moreover, under
Assumption~\ref{ass:weak_regularity}, this quantity may grow as the
initial time is approached. In particular, the first quadratic
interval requires special care because its interpolation stencil
contains \(t_0=0\). Consequently, the uniform \(O(h^3)\) interpolation
estimate used in the smooth-data analysis cannot be extended
uniformly to the initial region.

After the local interpolation errors are weighted by the fractional
kernel and accumulated over the Volterra history, order reduction may
therefore occur on a uniform mesh.

No universal convergence order is asserted here for the weakly
singular case. The observed rate may depend on the singularity
exponent \(\sigma\), the startup treatment, and the error quantity
being measured. Recovering higher-order convergence in this regime
generally requires an appropriate startup correction, a graded mesh,
or another treatment adapted to the initial singularity.

\subsubsection{Numerical exploration of finite-time stability}

Since the LIL scheme is a full-memory Volterra-type discretization,
standard characteristic-polynomial and root-locus techniques for
finite-step multistep methods do not directly apply. We therefore
restrict the present study to a numerical exploration of finite-time
stability for the specific implemented scheme: the implicit quadratic
(\(m=2\)) LIL method with linear startup, full memory, and a uniform
mesh. The resulting numerical stability domains should not be
interpreted as analytical absolute-stability regions.

Consider the linear test equation
\begin{equation*}
{}^C D_t^\alpha y(t)=\lambda y(t),
\qquad 0<\alpha<1,
\label{eq:testeq_stability}
\end{equation*}
and set
\[
z=h^\alpha\lambda.
\]
The assembled implicit quadratic LIL scheme then gives
\[
y_{n+1}
=
y_0+
\frac{z}{\Gamma(\alpha)}
\left[
\omega_{n+1,n+1}y_{n+1}
+
\sum_{\ell=0}^{n}
\omega_{n+1,\ell}y_\ell
\right],
\]
or, equivalently,
\begin{equation*}
\left(
1-
\frac{z}{\Gamma(\alpha)}
\omega_{n+1,n+1}
\right)y_{n+1}
=
y_0+
\frac{z}{\Gamma(\alpha)}
\sum_{\ell=0}^{n}
\omega_{n+1,\ell}y_\ell.
\label{eq:lil_stability_recurrence}
\end{equation*}
This is the recurrence used to construct the numerical stability
diagrams.

 Since the test equation is linear, the implicit relation can be
solved directly,
\begin{equation*}
y_{n+1}
=
\frac{\displaystyle
y_0+
\frac{z}{\Gamma(\alpha)}
\sum_{\ell=0}^{n}
\omega_{n+1,\ell}y_\ell}
{\displaystyle
1-
\frac{z}{\Gamma(\alpha)}
\omega_{n+1,n+1}},
\label{eq:lil_stability_direct}
\end{equation*}
so that no fixed-point iteration is involved in this experiment.

For reproducibility, the recurrence was simulated for \(N=250\) time
steps with \(y_0=1\) on a uniform \(200\times200\) grid in
\[
\operatorname{Re}(z)\in[-12,8],
\qquad
\operatorname{Im}(z)\in[-10,10].
\]
A grid point was rejected if
\[
\left|
1-
\frac{z}{\Gamma(\alpha)}
\omega_{n+1,n+1}
\right|<10^{-14},
\]
if a nonfinite value occurred, or if \(|y_n|>10^8\).

For the remaining points, finite-time stability was classified by a
relative non-growth criterion.

\noindent With
\[
n_1=\operatorname{round}(0.60N)=150,
\qquad
n_2=\operatorname{round}(0.80N)=200,
\]
define
\[
M_1=\max_{n_1\leq n\leq n_2}|y_n|,
\qquad
M_2=\max_{n_2\leq n\leq N}|y_n|.
\]
A point was classified as numerically stable when
\[
M_2\leq1.05\,M_1.
\]
Thus, the reported contours represent finite-time numerical stability
boundaries based on a relative non-growth criterion, rather than
analytical asymptotic stability boundaries.

\begin{figure}[H]
\centering
\includegraphics[width=0.5\textwidth,height=0.6\textheight,keepaspectratio]{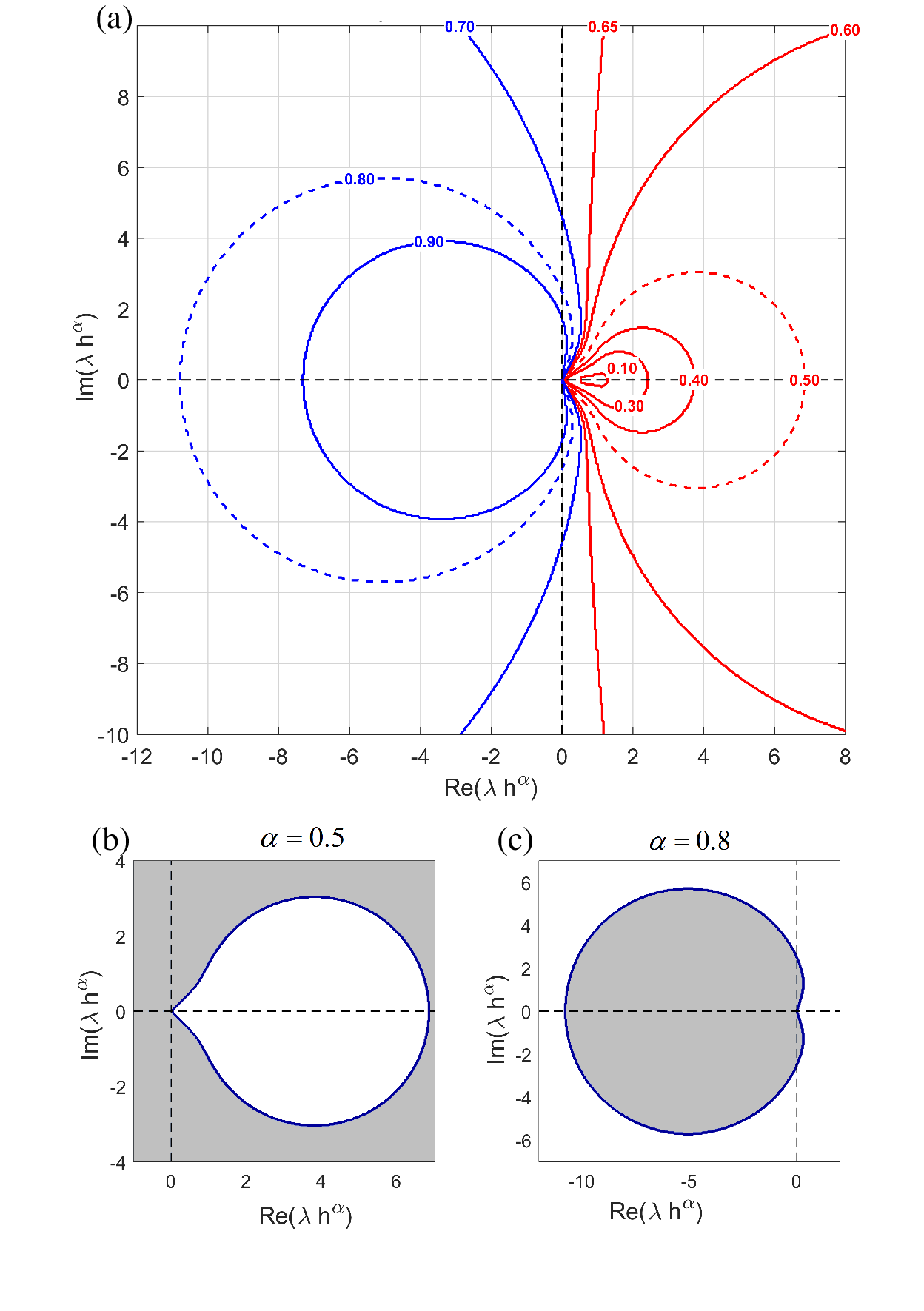}
\caption{Finite-time numerical stability exploration for the implemented
implicit quadratic LIL scheme applied to the fractional linear test
equation. (a) Numerically determined stability contours for several
values of the fractional order \(\alpha\); (b) numerically classified
stable set for \(\alpha=0.5\); (c) numerically classified stable set for
\(\alpha=0.8\). The classification is based on \(N=250\) time steps and
the relative non-growth criterion described in the text. These diagrams
represent finite-time numerical evidence and not analytical absolute
stability regions.}
\label{stabilitate}
\end{figure}

Figure~\ref{stabilitate}(a) shows the resulting contours for several
values of \(\alpha\), while Figures~\ref{stabilitate}(b) and
\ref{stabilitate}(c) show representative domains for \(\alpha=0.5\)
and \(\alpha=0.8\), respectively. For the numerical parameters used
here, the stable set depends visibly on \(\alpha\), with parts of the
numerically classified region becoming larger as \(\alpha\) increases.
This observation is empirical and is restricted to the chosen
finite-time criterion, computational domain, and number of time steps;
it does not imply a general monotonicity property of an analytical
stability region.

\section{Comparison with the fractional ABM method}\label{comparatie}

In this section, we compare the LIL method with the classical
fractional Adams--Bashforth--Moulton (ABM) predictor--corrector
method. In the implementation used here, ABM is applied in
predict--evaluate--correct--evaluate (PECE) form, with a single
Adams--Moulton correction. This implementation is referred to below
as ABM PECE.

\subsection{Accuracy comparison}
\label{sect5}

For the fractional ABM PECE method used here, the classical convergence
analysis gives the generic order \(1+\alpha\), \(0<\alpha<1\), under
the corresponding regularity assumptions; see, in particular,
\cite{doi2,liu2018}. For the complete startup-included LIL discretization,
Theorem~2.15 gives
\[
\max_{1\le n\le N}|y(t_n)-y_n^{\mathrm{LIL}}|
\le C h^{2+\alpha},
\qquad 0<\alpha<1.
\]
Thus, under the respective regularity assumptions associated with
these estimates, the generic theoretical orders of the two complete
discretizations are \(1+\alpha\) and \(2+\alpha\), respectively.

The LIL estimate results from two distinct consistency contributions.
The quadratic assembled part contributes \(O(h^3)\), as established in
Theorem~\ref{thm:local_consistency}, whereas the linear startup
contribution is \(O(h^{2+\alpha})\). Since
\[
2+\alpha<3,
\qquad 0<\alpha<1,
\]
the startup treatment determines the generic global order of the
complete implementation. For problems in which the leading startup
error vanishes or is unusually small, the third-order behavior of the
quadratic assembled part may nevertheless become visible over the
computed mesh range.

For weakly singular solutions on uniform meshes, the smoothness
assumptions underlying these estimates are generally not satisfied,
and both methods may exhibit order reduction. No universal reduced
order is therefore asserted here for the weakly singular case.

\subsection{Computational cost comparison}

Both methods are full-memory discretizations. At time level
\(t_{n+1}\), direct evaluation of the history term involves \(O(n)\)
previous values, and hence
\[
\sum_{n=0}^{N-1}O(n)=O(N^2).
\]
Thus, without fast convolution or other memory-acceleration techniques,
both methods have \(O(N^2)\) direct computational complexity.

The construction of the LIL coefficients is more elaborate because
the assembled weights combine backward quadratic interpolation with a
separate linear startup contribution. In the present implementation,
the complete LIL weight table is precomputed before time integration
and reused throughout the computation. This changes the computational
constants but not the quadratic asymptotic complexity.

The LIL corrector is solved by fixed-point iteration, whereas the
ABM PECE implementation uses a single correction based on the
predicted value. Provided that the number of LIL fixed-point
iterations per time step remains uniformly bounded with respect to
$N$, the nonlinear solution procedure changes only the computational
constant and not the $O(N^2)$ complexity. Actual execution times may
nevertheless differ because of the coefficient construction, number
of fixed-point iterations required by LIL, function-evaluation cost,
memory management, and implementation details.

\subsection{Efficiency: Accuracy versus computational cost}
\label{sec:efficiency}

The theoretical convergence orders discussed above can be combined
with the direct full-memory complexity to obtain an asymptotic
cost-to-accuracy comparison. Suppose
\[
E_{\rm meth}
\approx
C_{\rm meth}h^p
=
C_{\rm meth}
\left(\frac{T}{N}\right)^p,
\]
where \(p\) is the convergence order and \(C_{\rm meth}>0\) is a
method- and problem-dependent constant independent of \(h\) and \(N\).
To achieve an error tolerance \(\varepsilon\), we have
\[
N_{\rm meth}
=
O\!\left(\varepsilon^{-1/p}\right).
\]
Since a direct full-memory implementation requires \(O(N^2)\) work,
\[
\operatorname{Cost}_{\rm meth}
=
O\!\left(\varepsilon^{-2/p}\right).
\]

For the ABM PECE method, with generic theoretical order
\(p=1+\alpha\),
\[
N_{\mathrm{ABM}}
=
O\!\left(\varepsilon^{-1/(1+\alpha)}\right),
\qquad
\mathrm{Cost}_{\mathrm{ABM}}
=
O\!\left(\varepsilon^{-2/(1+\alpha)}\right).
\]
For the complete LIL implementation, whose generic smooth-data order
is \(2+\alpha\),
\[
N_{\rm LIL}
=
O\!\left(\varepsilon^{-1/(2+\alpha)}\right),
\qquad
\operatorname{Cost}_{\rm LIL}
=
O\!\left(\varepsilon^{-2/(2+\alpha)}\right).
\]
Since
\[
\frac{2}{2+\alpha}
<
\frac{2}{1+\alpha},
\qquad 0<\alpha<1,
\]
the complete LIL method has a more favorable asymptotic
cost-to-accuracy exponent than the ABM PECE method for the direct
full-memory implementations considered here.

This comparison concerns asymptotic exponents rather than measured
execution times. The constants hidden in the \(O(\cdot)\) notation
are method- and problem-dependent, and practical performance also
depends on coefficient construction, nonlinear iteration counts,
function-evaluation cost, memory management, and startup effects.
For weakly singular solutions, the comparison must instead be based
on the convergence rates actually attained on the chosen mesh.

The main properties of the two full-memory discretizations are
summarized in Table~\ref{tab:summary}, while the corresponding cost-to-accuracy
scaling is reported in Table~\ref{tab:efficiency}.

\begin{table}[H]
\centering
\small
\caption{Summary comparison of the fractional ABM PECE and complete LIL discretizations.}
\label{tab:summary}
\begin{tabularx}{\linewidth}{@{}lXX@{}}
\toprule
Property & ABM PECE & LIL\\
\midrule
History approximation & Piecewise linear product integration & Backward quadratic interpolation with linear startup\\
Memory & Full memory & Full memory\\
Corrector & Single PECE correction & Implicit\\
Predictor & Provides the predicted value used in the correction & Used as initial guess for fixed-point iteration\\
Theoretical global order & \(O(h^{1+\alpha})\) & \(O(h^{2+\alpha})\)\\
Direct work per step & \(O(n)\) & \(O(n)\)\\
Direct total complexity & \(O(N^2)\) & \(O(N^2)\)\\
\bottomrule
\end{tabularx}
\end{table}

\begin{table}[!htbp]
\centering
\small
\caption{Asymptotic cost-to-accuracy comparison for direct full-memory implementations under the respective regularity assumptions used in the convergence estimates.}
\label{tab:efficiency}
\begin{tabular*}{\linewidth}{@{}l@{\extracolsep{\fill}}ccc@{}}
\toprule
Method & Global order \(p\) & Required steps & Direct computational cost\\
\midrule
ABM PECE & \(1+\alpha\) & \(O(\varepsilon^{-1/(1+\alpha)})\) & \(O(\varepsilon^{-2/(1+\alpha)})\)\\
Complete LIL & \(2+\alpha\) & \(O(\varepsilon^{-1/(2+\alpha)})\) & \(O(\varepsilon^{-2/(2+\alpha)})\)\\
\bottomrule
\end{tabular*}
\end{table}

\section{Numerical experiments}\label{numeric}

The numerical experiments illustrate the convergence behavior of
the LIL method and compare it with the fractional ABM PECE method
on uniform meshes. For LIL, the fractional Adams--Bashforth
predictor is used as an initial guess and the implicit corrector is
solved by fixed-point iteration with
\[
\mathrm{tol}=10^{-12}
\]
and a maximum of 100 iterations. The ABM implementation uses the
classical predictor--evaluate--correct--evaluate (PECE) procedure
with a single correction.

Four numerical tests are considered, in the order presented below.
Example~1 is a smooth polynomial problem exhibiting favorable startup
behavior and approximately third-order convergence for LIL. It is
followed by a startup sensitivity test with a smooth forcing satisfying
\(g''(0)\neq0\), designed to expose explicitly the effect of the linear
initialization and the resulting \(2~+~\alpha\) maximum-norm behavior.
Example~2 has a smooth exact solution but a composite forcing term
outside the smooth-data assumptions, whereas Example~3 has reduced
initial regularity in the exact solution. Together, these tests
illustrate the effects of interpolation order, startup treatment, and
regularity on the observed convergence behavior.

All experiments are performed for
\[
\alpha=0.3,\qquad 0.5,\qquad 0.8.
\]
In the figures, LIL approximations are shown in blue and ABM
approximations in red; solid, dashed, and dotted lines correspond to
\(\alpha=0.3\), \(0.5\), and \(0.8\), respectively, and exact solutions
are shown in black.

For all four tests, we consider the first-step, terminal, and maximum
nodal errors
\[
E_1(N)=|y(t_1)-y_1|,
\qquad
E_T(N)=|y(T)-y_N|,
\]
and
\[
E_{\max}(N)=E_\infty(N)
=
\max_{0\leq n\leq N}|y(t_n)-y_n|.
\]
For successive mesh refinements, the experimental order of convergence
is computed as
\[
\mathrm{EOC}
=
\log_2\left(\frac{E(N)}{E(2N)}\right).
\]
Table~\ref{tab:combined_orders} summarizes fitted convergence orders
based on \(E_\infty\). Figures~\ref{fig:ex11},
\ref{fig:ex111}, \ref{fig:ex22}, and \ref{fig:ex33} display the
corresponding numerical results and the three error measures for
Example~1, the startup sensitivity test, Example~2, and Example~3,
respectively.

\begin{table}[H]
\centering
\footnotesize
\caption{Observed convergence orders based on the maximum nodal error
\(E_\infty(N)=E_{\max}(N)\) for Examples~1--3 and the startup sensitivity
test. Here, ABM denotes the fractional
Adams--Bashforth--Moulton PECE implementation.
The reported values are obtained from least-squares fits
over the four finest tested meshes. For the startup test, \(g(t)=t^2\) and
\(g''(0)=2\neq0\).}
\label{tab:combined_orders}

\begin{tabular*}{\linewidth}{@{}l@{\extracolsep{\fill}}lcccccc@{}}
\toprule
& & \multicolumn{2}{c}{\(\alpha=0.3\)}
& \multicolumn{2}{c}{\(\alpha=0.5\)}
& \multicolumn{2}{c}{\(\alpha=0.8\)}\\
\cmidrule(lr){3-4}
\cmidrule(lr){5-6}
\cmidrule(lr){7-8}
Test & Regularity
& ABM & LIL
& ABM & LIL
& ABM & LIL\\
\midrule

Example~1
& Smooth
& 1.97 & 2.98
& 1.99 & 2.99
& 2.00 & 3.00\\

Example~2
& Reduced regularity of \(g\)
& 1.30
& 2.04
& 1.49
& 2.01
& 1.77
& 2.00\\

Example~3
& Weak initial singularity
& 1.99 & 2.00
& 2.00 & 2.00
& 1.97 & 2.00\\

Startup test
& \(g(t)=t^2,\;g''(0)=2\)
& 1.98 & 2.30
& 2.00 & 2.50
& 2.00 & 2.80\\

\bottomrule
\end{tabular*}
\end{table}

\subsection*{Example 1: Smooth polynomial test problem}

Consider the equation
\begin{equation*}
{}^C D_t^\alpha y(t)
=
\frac{\Gamma(5)}{\Gamma(5-\alpha)}\,t^{4-\alpha}
+
\frac{\Gamma(6)}{\Gamma(6-\alpha)}\,t^{5-\alpha},
\qquad t\in[0,1],
\label{exe1}
\end{equation*}
with
\[
y(0)=0.
\]
The exact solution is
\[
y(t)=t^4+t^5.
\]
Along the exact solution, the Volterra forcing is
\[
g(t)
=
\frac{\Gamma(5)}{\Gamma(5-\alpha)}\,t^{4-\alpha}
+
\frac{\Gamma(6)}{\Gamma(6-\alpha)}\,t^{5-\alpha},
\]
which satisfies the smooth-data regularity required in the analysis.

\begin{figure}[H]
\centering
\includegraphics[scale=0.43]{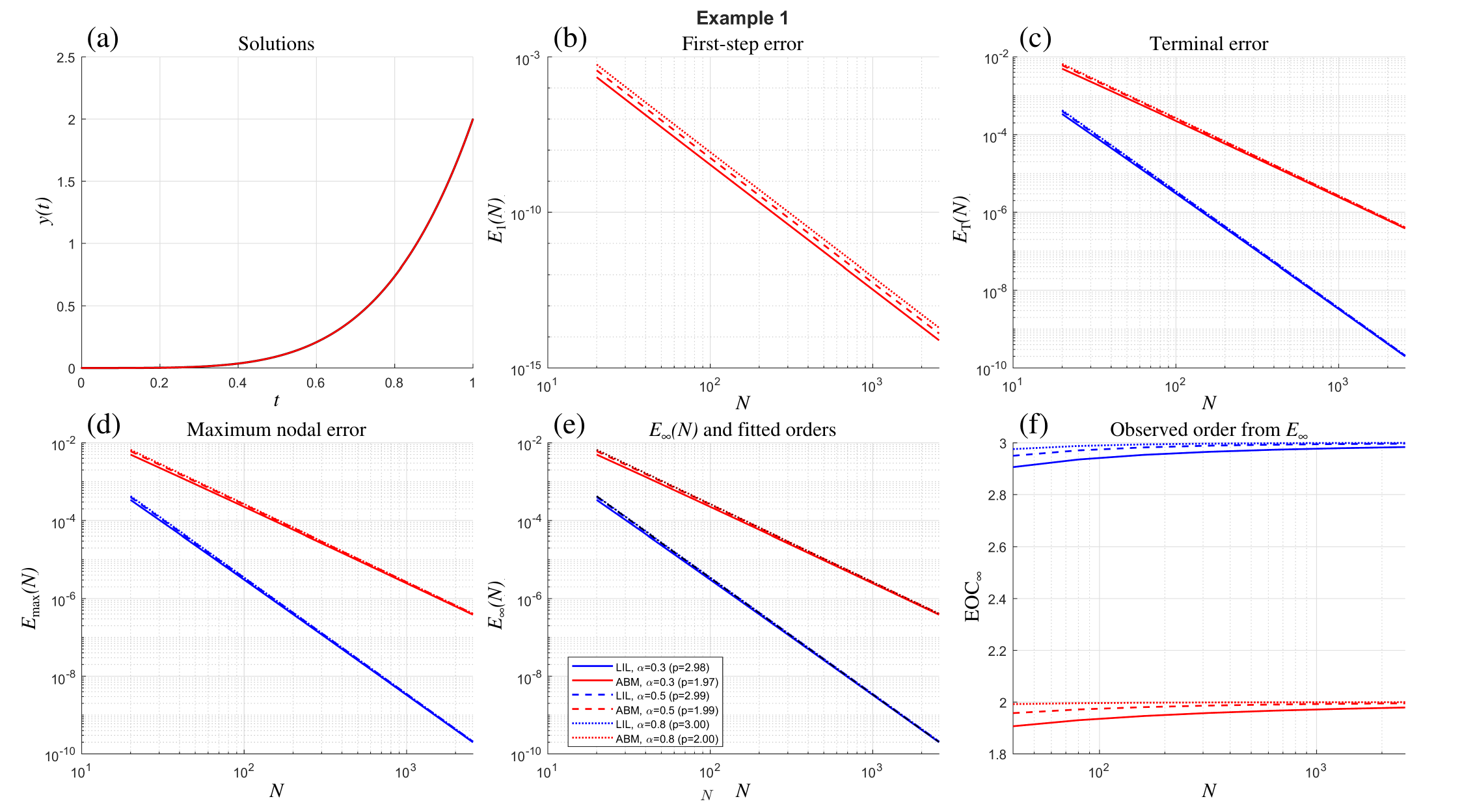}
\caption{Numerical results for Example~1 for
$\alpha=0.3,0.5,0.8$.
LIL approximations are shown in blue and
ABM approximations in red;
solid, dashed, and dotted curves correspond to
$\alpha=0.3,0.5,0.8$, respectively.
(a) Exact and numerical solutions on the finest
tested mesh.
(b)--(d) First-step error $E_1(N)$, terminal
error $E_T(N)$, and maximum nodal error
$E_{\max}(N)$, respectively.
(e) Maximum error $E_\infty(N)=E_{\max}(N)$
and fitted convergence orders.
(f) Experimental order of convergence computed
from $E_\infty(N)$.
The observed maximum-norm convergence orders
are approximately two for ABM and three for LIL.}
\label{fig:ex11}
\end{figure}

The numerical results are shown in Figure~\ref{fig:ex11} and summarized
in Table~\ref{tab:combined_orders}. The fitted maximum-norm slopes are
approximately \(2\) for ABM and \(3\) for LIL, with only weak
dependence on \(\alpha\). The observed third-order LIL behavior is
consistent with the \(O(h^3)\) quadratic assembled contribution and
represents a favorable case in which the lower-order startup contribution
does not determine the observed maximum-norm error over the computed
mesh range.

Indeed, the first-step errors are substantially smaller than the
terminal and maximum nodal errors. This favorable startup behavior is
consistent with the high-order vanishing of the forcing near the
initial time and explains why an order close to three can be observed
without contradicting the generic \(O(h^{2+\alpha})\) estimate for the
complete startup-included scheme.

\subsection*{Startup sensitivity test}

To expose the effect of the linear startup treatment, consider
\[
{}^C D_t^\alpha y(t)=t^2,
\qquad
y(0)=0,
\qquad
t\in[0,1].
\]
Here
\[
g(t)=t^2,
\qquad
g''(0)=2\neq0,
\]
and the exact solution is
\[
y(t)
=
\frac{2}{\Gamma(3+\alpha)}t^{2+\alpha}.
\]

\begin{figure}[H]
\centering
\includegraphics[scale=0.45]{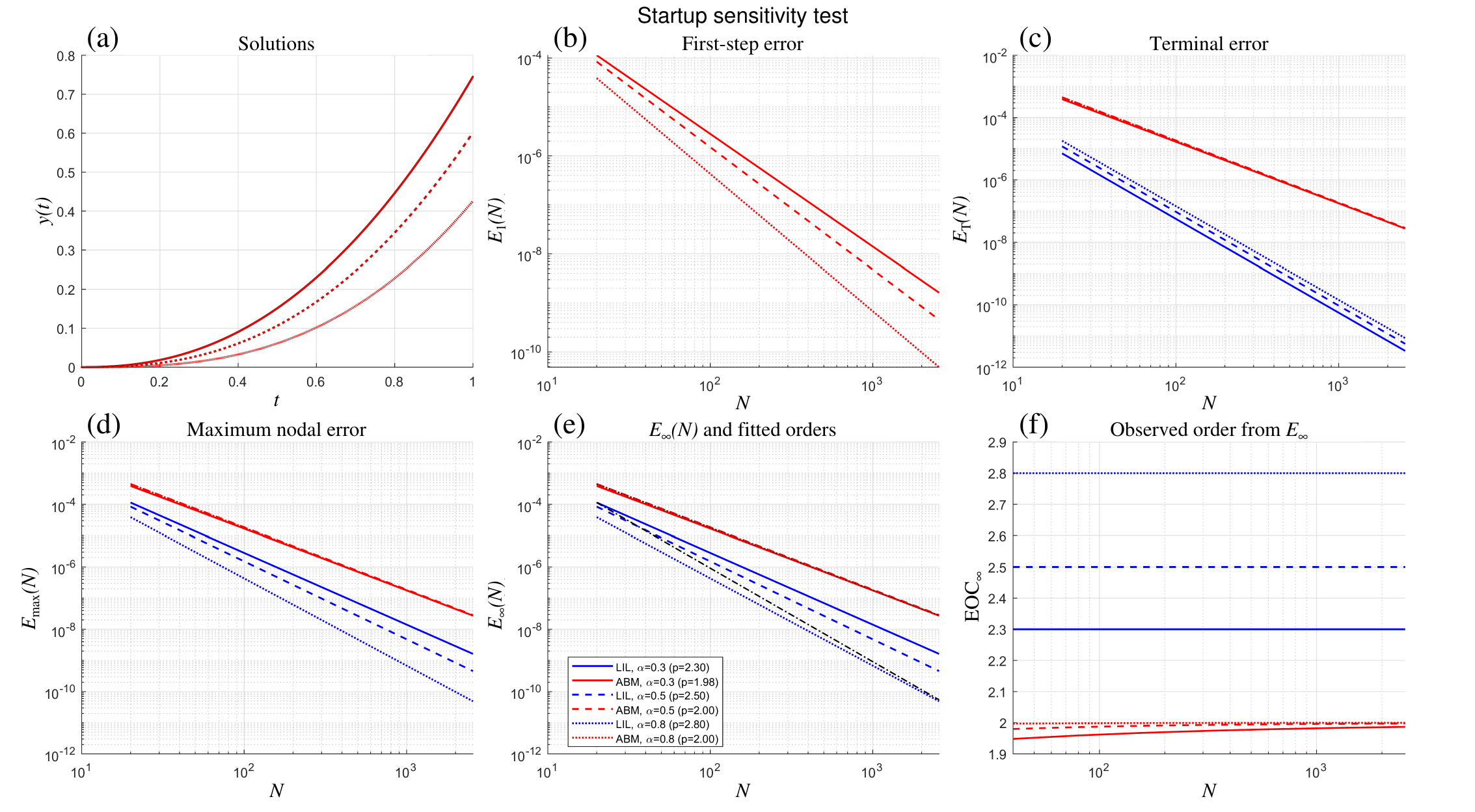}
\caption{Startup sensitivity test for
\({}^C D_t^\alpha y=t^2\), for which \(g''(0)=2\neq0\), using
\(\alpha=0.3,0.5,0.8\).
LIL approximations are shown in blue and ABM (PECE) approximations in red;
solid, dashed, and dotted curves correspond to
\(\alpha=0.3,0.5,0.8\), respectively.
(a) Exact and numerical solutions on the finest tested mesh.
(b)--(d) First-step error \(E_1(N)\), terminal error \(E_T(N)\), and
maximum nodal error \(E_{\max}(N)\), respectively.
(e) Maximum error \(E_\infty(N)=E_{\max}(N)\) and fitted convergence
orders.
(f) Experimental order of convergence computed from \(E_\infty(N)\).
For LIL, \(E_1\) and \(E_{\max}\) exhibit the orders
\(2+\alpha=2.3,2.5,2.8\), whereas the terminal error remains
third-order, directly revealing the limitation introduced by the
linear startup treatment.}
\label{fig:ex111}
\end{figure}

The first-step, terminal, and maximum nodal errors are reported
separately. The results are shown in Figure~\ref{fig:ex111} and
summarized in Table~\ref{tab:combined_orders}. For LIL, the first-step
error satisfies the predicted behavior
\[
E_1(N)=O(h^{2+\alpha}),
\]
with observed orders approximately \(2.3\), \(2.5\), and \(2.8\) for
\(\alpha=0.3\), \(0.5\), and \(0.8\), respectively. In this test, the
maximum nodal error is attained at the first node and therefore has the
same convergence rates.

By contrast, the terminal error is approximately third-order for all
three values of \(\alpha\). Thus, the reduced maximum-norm order is
generated by the linear startup treatment, while the subsequent
quadratic history approximation retains approximately third-order
behavior at the terminal point. This experiment directly illustrates
the theoretical distinction between the \(O(h^3)\) quadratic assembled
contribution and the generic \(O(h^{2+\alpha})\) convergence order of
the complete startup-included scheme.

\subsection*{Example 2: Nonlinear test problem with a smooth solution and
weakly singular forcing}

Consider the nonlinear equation
\begin{equation}
{}^C D_t^\alpha y(t)
=
\frac{\Gamma(3)}{\Gamma(3-\alpha)}\,t^{2-\alpha}
+
\sin(y(t))-\sin(t^2),
\qquad t\in[0,1],
\label{exe2}
\end{equation}
with
\[
y(0)=0.
\]
The exact solution is
\[
y(t)=t^2.
\]

The nonlinear term is globally Lipschitz with respect to the solution
variable. Indeed, for all \(u,v\in\mathbb{R}\),
\[
|\sin u-\sin v|\le |u-v|,
\]
so that the right-hand side of \eqref{exe2} is globally Lipschitz in
\(y\) with Lipschitz constant \(L=1\). Thus, unlike a quadratic
nonlinearity, this example satisfies the global Lipschitz assumption
used in the convergence analysis.

Although the exact solution is smooth, along the exact solution,
\[
g(t)=f(t,y(t))
=
\frac{\Gamma(3)}{\Gamma(3-\alpha)}\,t^{2-\alpha}
\]
because
\[
\sin(y(t))-\sin(t^2)=0.
\]
Consequently,
\[
g^{(3)}(t)=C_\alpha t^{-1-\alpha},
\]
with \(C_\alpha\neq0\), so \(g^{(3)}\) is unbounded as
\(t\to0^+\). Hence, the example satisfies the global Lipschitz
condition in the solution variable while remaining outside the
smooth-data assumption \(g\in C^3[0,T]\).

\begin{figure}[H]
\centering
\includegraphics[scale=0.44]{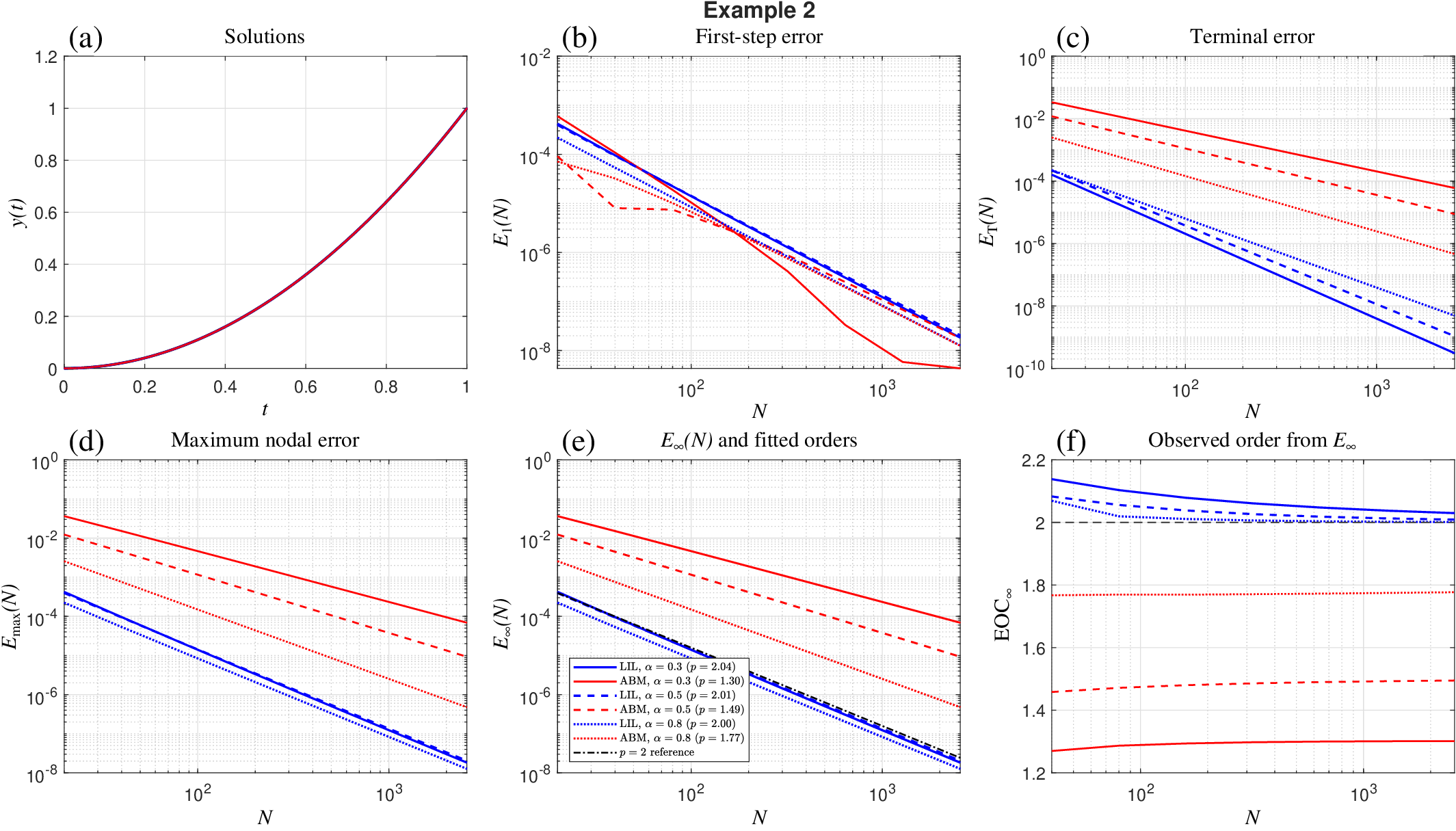}
\caption{Numerical results for Example~2 for
$\alpha=0.3,0.5,0.8$.
LIL approximations are shown in blue and ABM approximations in red;
solid, dashed, and dotted curves correspond to
$\alpha=0.3,0.5,0.8$, respectively.
(a) Exact solution and numerical approximations on the finest tested
mesh.
(b)--(d) First-step error $E_1(N)$, terminal error $E_T(N)$, and
maximum nodal error $E_{\max}(N)$, respectively.
(e) Maximum error $E_\infty(N)=E_{\max}(N)$ together with the
fitted convergence orders $p$, obtained by least-squares fits over
the four finest meshes.
(f) Experimental order of convergence computed from $E_\infty(N)$.
The LIL scheme exhibits approximately second-order convergence in the
maximum norm for all three fractional orders, whereas the ABM results
show lower $\alpha$-dependent rates, empirically close to $1+\alpha$.}
\label{fig:ex22}
\end{figure}

Figure~\ref{fig:ex22} and Table~\ref{tab:combined_orders} show that
the LIL method retains an observed maximum-norm order close to two for
all three fractional orders. Here, \(p\) denotes the fitted convergence
order obtained by a least-squares fit of
\(\log E_\infty\) versus \(\log h\) over the four finest meshes,
that is,
\[
E_\infty \approx C h^p.
\]
The fitted values of \(p\) for LIL are \(2.04\), \(2.01\), and \(2.00\)
for \(\alpha=0.3\), \(0.5\), and \(0.8\), respectively. In contrast,
the corresponding ABM PECE values are \(1.30\), \(1.49\), and \(1.77\).
These values are numerically close to \(1+\alpha\), although this
observation is empirical and is not intended as a general convergence
statement for the ABM method.

Thus, for this reduced-regularity problem, the nearly third-order
behavior observed for LIL in Example~1 is no longer present. The
results illustrate the dependence of the convergence behavior on the
regularity of the Volterra forcing. In particular, outside the
smooth-data regime, the observed order should not be described by a
universal formula depending only on \(\alpha\).

To assess the influence of the nonlinear stopping criterion for the
implicit LIL corrector, we repeated the LIL computation for Example~2
on the refined mesh \(N=640\) using
\[
\texttt{tol}=10^{-10},\qquad
10^{-12},\qquad
10^{-14}.
\]
Table~\ref{tab:fp_sensitivity} shows that the maximum nodal error is
essentially insensitive to the fixed-point stopping tolerance over the
range \(10^{-10}\)--\(10^{-14}\). Tightening the tolerance increases
the number of fixed-point iterations, as expected, but produces no
meaningful improvement in the discretization error. This confirms that
the tolerance \(\mathrm{tol}=10^{-12}\) used in the numerical
experiments is sufficiently small for the reported LIL errors to be
governed by the discretization rather than by the nonlinear iteration.

\begin{table}[H]
\centering
\small
\renewcommand{\arraystretch}{1.05}

\caption{Sensitivity of the nonlinear fixed-point solution of the
implicit LIL corrector to the stopping tolerance for Example~2 on the
representative refined mesh \(N=640\)
(\(h=1.5625\times10^{-3}\)). Since the ABM comparison method is
implemented in PECE form with a single correction, no nonlinear
fixed-point iteration is involved for ABM and it is therefore not
included in this tolerance-sensitivity test. The quantity
\(E_\infty\) denotes the maximum nodal error, \(\bar{k}\) the mean number
of fixed-point iterations per time step, and \(k_{\max}\) the maximum
number of iterations. No failed nonlinear solves were observed in any
of the reported computations.}
\label{tab:fp_sensitivity}

\begin{tabular*}{\linewidth}{@{}l@{\extracolsep{\fill}}llll@{}}
\toprule
\(\alpha\) & \(\mathrm{tol}\)
& \(E_\infty^{\rm LIL}\)
& \(\overline{k}_{\rm LIL}\)
& \(k_{\max,\rm LIL}\)\\
\midrule

0.3 & \(10^{-10}\)
& \(3.056\times10^{-7}\)
& 8.49 & 9\\
0.3 & \(10^{-12}\)
& \(3.057\times10^{-7}\)
& 10.50 & 11\\
0.3 & \(10^{-14}\)
& \(3.057\times10^{-7}\)
& 12.52 & 13\\

\addlinespace

0.5 & \(10^{-10}\)
& \(3.316\times10^{-7}\)
& 5.84 & 6\\
0.5 & \(10^{-12}\)
& \(3.316\times10^{-7}\)
& 6.95 & 7\\
0.5 & \(10^{-14}\)
& \(3.316\times10^{-7}\)
& 7.98 & 8\\

\addlinespace

0.8 & \(10^{-10}\)
& \(2.027\times10^{-7}\)
& 3.99 & 4\\
0.8 & \(10^{-12}\)
& \(2.027\times10^{-7}\)
& 4.97 & 5\\
0.8 & \(10^{-14}\)
& \(2.027\times10^{-7}\)
& 5.90 & 6\\

\bottomrule
\end{tabular*}
\end{table}

\subsection*{Example 3: A mildly weakly singular solution}

Consider
\begin{equation*}
{}^C D_t^\alpha y(t)
=
\Gamma(2+\alpha)\,t
+
\frac{\Gamma(3)}{\Gamma(3-\alpha)}\,t^{2-\alpha},
\qquad t\in[0,1],
\label{exe3}
\end{equation*}
with
\[
y(0)=0.
\]
The exact solution is
\[
y(t)=t^{1+\alpha}+t^2.
\]
Its initial regularity is reduced because
\[
y''(t)
=
\alpha(1+\alpha)t^{\alpha-1}+2,
\]
which is unbounded as \(t\to0^+\) for \(0<\alpha<1\). Thus, this
example also lies outside the smooth-data regime.

\begin{figure}[H]
\centering
\includegraphics[scale=0.45]{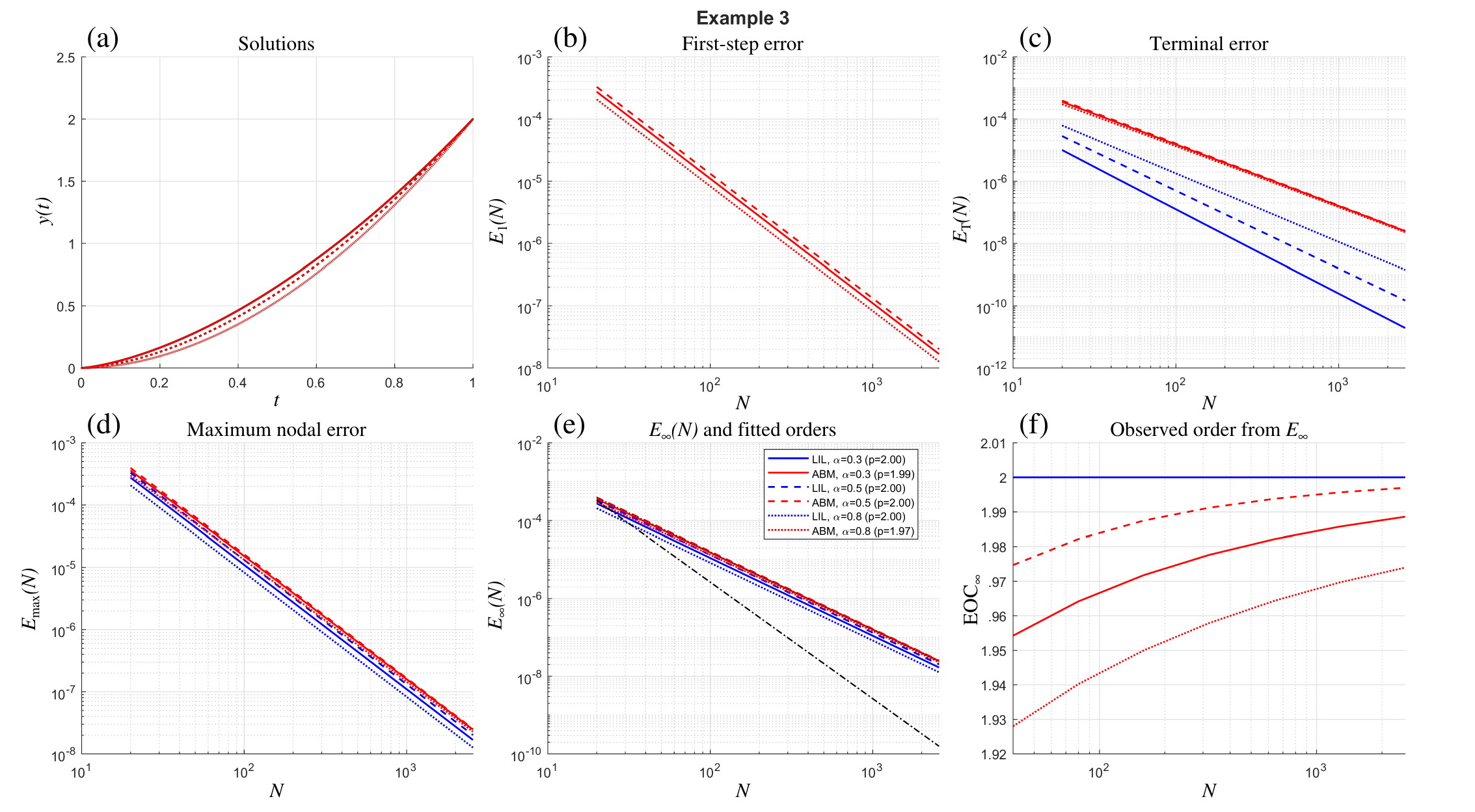}
\caption{Numerical results for Example~3 for
\(\alpha=0.3,0.5,0.8\).
LIL approximations are shown in blue and ABM approximations in red;
solid, dashed, and dotted curves correspond to
\(\alpha=0.3,0.5,0.8\), respectively.
(a) Exact solutions and numerical approximations on the finest tested mesh;
here the exact solution depends on \(\alpha\).
(b)--(d) First-step error \(E_1(N)\), terminal error \(E_T(N)\), and
maximum nodal error \(E_{\max}(N)\), respectively.
(e) Maximum error \(E_\infty(N)=E_{\max}(N)\) together with fitted
asymptotic slopes.
(f) Experimental order of convergence computed from \(E_\infty(N)\).
The separate error measures show an approximately second-order behavior
in the maximum norm for both methods over the tested mesh range, despite
the weak initial singularity.}
\label{fig:ex33}
\end{figure}

The results in Figure~\ref{fig:ex33} and
Table~\ref{tab:combined_orders} again show maximum-norm convergence
rates close to \(2\) for both methods. The fitted \(E_\infty\) slopes
for LIL are approximately \(2.00\) for all three fractional orders,
whereas those for ABM PECE are approximately
\(1.99\), \(2.00\), and \(1.97\), respectively.

Hence, the third-order behavior observed for LIL in the favorable
smooth problem of Example~1 is not retained when the required initial
regularity is absent. This provides a complementary illustration of
order reduction on uniform meshes and supports the conclusion that,
for weakly singular fractional problems, the observed rate depends on
the regularity structure, startup treatment, and error measure rather
than on a universal reduced-order formula in terms of \(\alpha\) alone.

\subsection{Discussion of the numerical results}

The experiments reveal three distinct behaviors. In the smooth
polynomial problem of Example~1, ABM PECE exhibits approximately
second-order convergence, while LIL displays approximately third-order
behavior. The latter is a favorable case in which the startup
contribution is sufficiently small that the \(O(h^3)\) behavior of the
quadratic assembled part becomes visible.

The startup sensitivity test shows the generic startup mechanism more
directly. For \(g(t)=t^2\), the maximum error occurs at the first node
and has order \(2+\alpha\), in agreement with the convergence analysis
of the complete scheme, while the terminal error remains approximately
third-order.

Finally, in Examples~2 and~3, the regularity assumptions of the
smooth-data analysis are not satisfied. In Example~2, LIL exhibits
approximately second-order maximum-norm convergence, whereas the
ABM PECE rates are lower and depend on \(\alpha\), with fitted values
close to \(1+\alpha\). In Example~3, both methods exhibit
approximately second-order maximum-norm convergence over the tested
mesh range. These results emphasize that the observed convergence
of a full-memory fractional discretization depends jointly on
interpolation accuracy, startup treatment, and initial regularity.
They also support the distinction made in the analysis between the
third-order consistency contribution of the quadratic assembled part
and the generic \(O(h^{2+\alpha})\) maximum-norm convergence estimate
for the complete startup-included LIL scheme.

\section{Conclusion}

In this work, we developed an implicit quadratic LIL method for
Caputo fractional differential equations based on the Volterra
integral formulation. The method combines a linear startup
approximation on the first subinterval with backward quadratic
Lagrange interpolation on the subsequent subintervals, leading to a
full-memory assembled product-integration discretization.

Under the stated smooth-data assumptions, the quadratic assembled
contribution has consistency order \(O(h^3)\). For the complete
startup-included scheme, however, the linear treatment of the first
subinterval contributes \(O(h^{2+\alpha})\), and the resulting
global maximum-norm estimate is
\[
\max_{1\leq n\leq N}|y(t_n)-y_n|
\leq C h^{2+\alpha},
\qquad 0<\alpha<1.
\]
Thus, the distinction between the third-order quadratic assembled
part and the generic order \(2+\alpha\) of the complete implementation
is essential.

Although the interpolation employed on each subinterval is local, the
assembled LIL discretization retains the full Volterra memory. At the
level of the local history approximation, LIL uses backward quadratic
interpolation through \(t_{k+1},t_k,t_{k-1}\), whereas the ABM PECE corrector is based on piecewise linear
product integration. For the test problems
considered here, the numerical results show higher accuracy of LIL in
the smooth-data regime, while for problems with reduced initial
regularity, the observed convergence behavior becomes problem
dependent. The separate first-step, terminal, and maximum errors
illustrate this distinction and avoid assigning a universal reduced
order in terms of \(\alpha\) alone.
The present analysis and implementation are restricted to uniform
meshes. Natural directions for further work include higher-order
startup corrections and graded-mesh extensions for weakly singular
solutions, a rigorous stability analysis of the full-memory implicit
scheme, fast algorithms for reducing the \(O(N^2)\) cost of direct
history evaluation, and extensions to fractional orders
\(1<\alpha<2\).

The MATLAB implementations of the proposed method are
freely available through MATLAB Central File Exchange:
LIL for commensurate Caputo FDE systems and LIL\_nc for both commensurate and non-commensurate
Caputo FDE systems.
The corresponding pseudocode, implementation details,
and calling sequences are provided in
\hyperref[app:LIL]{Appendix A}.

\section*{Use of Generative-Al tools declaration}
During the preparation of this work, the author used ChatGPT to improve the clarity and readability of the manuscript and to help debug the MATLAB code. After using this tool, the author reviewed and edited the content as needed and takes full responsibility for the content of the published article.
\section*{Acknowledgments}
The author sincerely thanks the reviewers for the care, rigor, and
constructive attention with which they evaluated the manuscript.
The author also gratefully acknowledges the Editor for
their careful handling of the manuscript.
\section*{Conflict of interest}
The author declares no conflicts of interest regarding this manuscript.
\section*{Funding statement}
 The author received no financial support for the research, authorship, or publication of this article.
\clearpage
\section*{Appendix}
\appendix

\section{Pseudocode for the LIL solver}\label{app:LIL}

For reproducibility, Algorithm~\ref{alg:LIL} summarizes the complete
startup-included implicit quadratic LIL implementation used in the
numerical experiments. The algorithm follows directly from the assembled
formulation developed in Section~2. The first interval is treated by
linear startup interpolation, while all subsequent intervals use the
backward quadratic rule. The fractional Adams--Bashforth predictor is
used only as an initial guess for the fixed-point iteration employed to
solve the implicit corrector.

The fixed-point iteration is terminated when
\[
\left\|
y_{n+1}^{(k+1)}-y_{n+1}^{(k)}
\right\|_\infty
\leq
\texttt{tol}\,
\max\left\{
1,
\left\|y_{n+1}^{(k+1)}\right\|_\infty
\right\},
\]
where \(\texttt{tol}=10^{-12}\) is used in the numerical experiments
unless otherwise stated. A maximum of \(\texttt{maxit}=100\)
fixed-point iterations per time step is allowed. If the convergence
criterion is not satisfied within this number of iterations, the MATLAB
implementation terminates the computation, and the unconverged iterate
is neither accepted nor propagated to subsequent time steps.

The complete MATLAB implementation for commensurate
systems, \texttt{LIL} \cite{lilcode}, is available through MATLAB
Central File Exchange (\href{https://www.mathworks.com/matlabcentral/fileexchange/183396-lil}{LIL download page}), together with its
generalization to non-commensurate systems,
\texttt{LIL\_nc} \cite{lilnc} (\href{https://www.mathworks.com/matlabcentral/fileexchange/183478-lil_nc}{LIL\_nc download page}), which also supports
commensurate systems.
For \texttt{LIL}, the calling sequence is
\[
[\texttt{t},\texttt{y},\texttt{itcount},\texttt{info}]
=
\texttt{LIL}(\texttt{fun},\texttt{tspan},\texttt{y0},
\texttt{alpha},\texttt{h},\texttt{tol},\texttt{maxit},\texttt{param}),
\]
where \texttt{tol} and \texttt{maxit} are the fixed-point parameters
described above, and the optional argument \texttt{param} can be used
to pass additional parameters to the right-hand side. Accordingly,
the user-supplied function may be defined either as
\texttt{fun(t,y)} or as \texttt{fun(t,y,param)}. The output
\texttt{itcount} records the number of fixed-point iterations required
at each time step, while \texttt{info} provides additional solver and
iteration diagnostics.

The default values \(\texttt{tol}=10^{-12}\) and
\(\texttt{maxit}=100\) were chosen conservatively so that the
fixed-point iteration error remains negligible relative to the
discretization error in the numerical tests. In particular,
\texttt{maxit} is only a safety limit and does not prescribe a fixed
number of correction iterations. Sensitivity tests showed no observable
improvement in the reported discretization errors when the tolerance
was tightened beyond \(10^{-12}\), whereas looser tolerances may affect
the results on sufficiently fine meshes.

To note that the routine \texttt{LIL\_nc} can be used for both
commensurate and non-commensurate systems.
If \texttt{alpha} is supplied as a scalar, the same
fractional order is automatically assigned to all
system components; otherwise, a vector of fractional
orders is required.
The calling sequence is
\[
[\texttt{t},\texttt{y},\texttt{itcount},\texttt{info}]
=
\texttt{LIL\_nc}(\texttt{fun},\texttt{tspan},\texttt{y0},
\texttt{alpha},\texttt{h},\texttt{tol},\texttt{maxit},
\texttt{alphatol},\texttt{param}),
\]
where \texttt{alpha} may contain the componentwise fractional orders
and \texttt{alphatol} is the tolerance used to group equal or nearly
equal orders; its default value is \(10^{-14}\).

\algrenewcommand\algorithmicindent{1.8em}
\begin{algorithm}[H]
\caption{High-Order LIL Method}
\label{alg:LIL}
\footnotesize
\begin{algorithmic}[1]
\Require \(f,t_0,T,y_0,0<\alpha<1,h_{\rm req},\mathrm{tol},\mathrm{maxit}\)

\State \(N=\left\lceil\dfrac{T-t_0}{h_{\rm req}}\right\rceil\),
\quad \(h=\dfrac{T-t_0}{N}\), \quad
       \(t_n=t_0+nh,\quad n=0,\ldots,N\)
\State \(f_0=f(t_0,y_0)\)
\State
\(c_P=h^\alpha/\Gamma(\alpha+1)\), \quad
\(c_C=h^\alpha/\Gamma(\alpha)\)

\Statex
\textbf{Precompute predictor and interval weights}

\For{\(j=0,\ldots,N-1\)}
    \State
    \(b_j=(j+1)^\alpha-j^\alpha\)

    \State
    \(\Delta_r(j)=(j+1)^{\alpha+r}-j^{\alpha+r}\),
    \quad \(r=0,1,2\)

    \State
    \(A_0(j)=\Delta_0(j)/\alpha\)

    \State
    \(A_1(j)=(j+1)\Delta_0(j)/\alpha
    -\Delta_1(j)/(\alpha+1)\)

    \State
    \(\displaystyle
    A_2(j)=
    \frac{(j+1)^2\Delta_0(j)}{\alpha}
    -\frac{2(j+1)\Delta_1(j)}{\alpha+1}
    +\frac{\Delta_2(j)}{\alpha+2}\)

    \State
    \(J_0^{(j)}=A_0(j)-A_1(j)\), \quad
    \(J_1^{(j)}=A_1(j)\)

    \State
    \(I_+^{(j)}=(A_2(j)+A_1(j))/2\), \quad
    \(I_0^{(j)}=A_0(j)-A_2(j)\), \quad
    \(I_-^{(j)}=(A_2(j)-A_1(j))/2\)
\EndFor

\Statex
\textbf{Time stepping}

\For{\(n=0,\ldots,N-1\)}

    \Statex
    \emph{Predictor}

    \State
    \(H_{n+1}^{P}
    =\sum_{k=0}^{n}b_{n-k}f_k\), \quad
    \(y_{n+1}^{P}=y_0+c_PH_{n+1}^{P}\)

    \Statex
    \emph{Assembly of implicit weights}

    \State
    Initialize \(C_\ell=0\), \quad
    \(\ell=0,\ldots,n+1\)

    \If{\(n=0\)}
        \State
        \(C_0=J_0^{(0)}\), \quad
        \(C_1=J_1^{(0)}\)
    \Else
        \State
        \(C_0\gets C_0+J_0^{(n)}\), \quad
        \(C_1\gets C_1+J_1^{(n)}\)

        \For{\(k=1,\ldots,n\)}
            \State
            \(j=n-k\)

            \State
            \(C_{k+1}\gets C_{k+1}+I_+^{(j)}\), \quad
            \(C_k\gets C_k+I_0^{(j)}\), \quad
            \(C_{k-1}\gets C_{k-1}+I_-^{(j)}\)
        \EndFor
    \EndIf

    \State
    \(c_{\rm new}=C_{n+1}\), \quad
    \(H_{n+1}^{C}=\sum_{\ell=0}^{n}C_\ell f_\ell\)

    \Statex
    \emph{Implicit fixed-point corrector}

    \State
    \(y_{\rm old}=y_{n+1}^{P}\), \quad
    \(\mathrm{converged}=\mathrm{false}\)

    \For{\(r=1,\ldots,\mathrm{maxit}\)}

        \State
        \(f_{\rm new}=f(t_{n+1},y_{\rm old})\)

        \State
        \(y_{\rm new}
        =
        y_0+c_C
        \bigl(
        H_{n+1}^{C}
        +c_{\rm new}f_{\rm new}
        \bigr)\)

        \If{
        \(\|y_{\rm new}-y_{\rm old}\|_\infty
        \leq
        \mathrm{tol}
        \max\{1,\|y_{\rm new}\|_\infty\}\)
        }
            \State
            \(\mathrm{converged}=\mathrm{true}\)
            \State
            \textbf{break}
        \EndIf

        \State
        \(y_{\rm old}\gets y_{\rm new}\)

    \EndFor

    \If{not converged}
        \State
        \textbf{return nonlinear-solver failure}
    \EndIf

    \State
    \(y_{n+1}=y_{\rm new}\), \quad
    \(f_{n+1}=f(t_{n+1},y_{n+1})\), \quad
    \(k_{n+1}=r\)

\EndFor

\State \Return $\{t_n,y_n\}_{n=0}^{N}$ and $\{k_n\}_{n=1}^{N}$
\end{algorithmic}
\end{algorithm}


\begin{thebibliography}{100}

\bibitem{pod}
I.~Podlubny,
\emph{Fractional Differential Equations},
Academic Press, San Diego, 1999.

\bibitem{liz}
C.~Li, F.~Zeng,
\emph{Numerical Methods for Fractional Calculus},
CRC Press, Boca Raton, 2015.
\url{https://doi.org/10.1201/b18503}

\bibitem{car}
A.~Cardone, M.~Donatelli, F.~Durastante, R.~Garrappa,
M.~Mazza, M.~Popolizio, \emph{Fractional Differential Equations:
Modeling, Discretization, and Numerical Solvers},
Springer INdAM Series, Vol.~50,
Springer, Singapore, 2023.
\url{https://doi.org/10.1007/978-981-19-7716-9}

\bibitem{cinci5}
K.~Diethelm,
Smoothness properties of solutions of Caputo-type fractional
differential equations,
\emph{Fract. Calc. Appl. Anal.},
\textbf{10} (2007), 151--160.

\bibitem{patru4}
C.~Lubich,
Fractional linear multistep methods for Abel--Volterra integral
equations of the second kind,
\emph{Math. Comp.},
\textbf{45} (1985), 463--469.
\url{https://doi.org/10.2307/2008136}

\bibitem{lub}
C.~Lubich,
Fractional linear multistep methods for Abel--Volterra integral
equations of the first kind,
\emph{IMA J. Numer. Anal.},
\textbf{7} (1987), 97--106.
\url{https://doi.org/10.1093/imanum/7.1.97}

\bibitem{opt8}
Y.~Zhou, C.~Li, M.~Stynes,
A fast second-order predictor--corrector method for a nonlinear
time-fractional Benjamin--Bona--Mahony--Burgers equation,
\emph{Numer. Algorithms},
\textbf{95} (2024), 693--720.
\url{https://doi.org/10.1007/s11075-023-01586-x}

\bibitem{zu}
Y.~Zhou, J.~L.~Suzuki, C.~Zhang, M.~Zayernouri,
Implicit-explicit time integration of nonlinear fractional
differential equations,
\emph{Appl. Numer. Math.},
\textbf{156} (2020), 555--583.
\url{https://doi.org/10.1016/j.apnum.2020.04.006}

\bibitem{noua9}
I.~O.~Sarumi, K.~M.~Furati, K.~Mustapha, A.~Q.~M.~Khaliq,
Efficient high-order exponential time differencing methods for
nonlinear fractional differential models,
\emph{Numer. Algorithms},
\textbf{92} (2023), 1261--1288.
\url{https://doi.org/10.1007/s11075-022-01339-2}

\bibitem{zece10}
S.~Bu, Y.~Jeon,
Higher-order predictor--corrector methods for fractional
Benjamin--Bona--Mahony--Burgers' equations,
\emph{J. Appl. Math. Comput.},
\textbf{71} (2025), 1--30.
\url{https://doi.org/10.1007/s12190-024-02223-z}

\bibitem{unspe11}
Y.~Jeon, S.~Bu,
Numerical approach for time-fractional Burgers' equation via a
combination of Adams--Moulton and linearized technique,
\emph{J. Math. Chem.},
\textbf{62} (2024), 1189--1208.
\url{https://doi.org/10.1007/s10910-024-01589-6}

\bibitem{Chablaoui2025}
S.~Chablaoui, L.~Sadek, E.~M.~Sadek,
The quantum Adams--Bashforth--Moulton fractional method for solving
quantum fractional differential equations,
\emph{J. Appl. Math. Comput.},
\textbf{71}(Suppl~1) (2025), 1001--1031.
\url{https://doi.org/10.1007/s12190-025-02509-w}

\bibitem{SadekAlgefary2025}
L.~Sadek, A.~Algefary,
Efficient scheme for solving tempered fractional quantum differential
problem,
\emph{Fractal Fract.},
\textbf{9} (2025), 709.
\url{https://doi.org/10.3390/fractalfract9110709}

\bibitem{sase6}
K.~Diethelm,
\emph{The Analysis of Fractional Differential Equations:
An Application-Oriented Exposition Using Differential Operators
of Caputo Type},
Springer, Berlin, Heidelberg, 2010.
\url{https://doi.org/10.1007/978-3-642-14574-2}

\bibitem{sapte7}
F.~Mokhtarnezhadazar,
A high order predictor--corrector method with non-uniform meshes
for fractional differential equations,
\emph{Fract. Calc. Appl. Anal.},
\textbf{27} (2024), 2577--2605.
\url{https://doi.org/10.1007/s13540-024-00303-2}

\bibitem{sty}
M.~Stynes, E.~O'Riordan, J.~L.~Gracia,
Error analysis of a finite difference method on graded meshes for a
time-fractional diffusion equation,
\emph{SIAM J. Numer. Anal.},
\textbf{55} (2017), 1057--1079.
\url{https://doi.org/10.1137/16M1082329}

\bibitem{raj}
H.~Madduri, N.~R.~Gande,
Higher order graded mesh scheme for time fractional differential
equations,
\emph{Comput. Appl. Math.},
\textbf{44} (2025), 220.
\url{https://doi.org/10.1007/s40314-025-03186-y}

\bibitem{liu2018}
Y.~Liu, J.~Roberts, Y.~Yan,
Detailed error analysis for a fractional Adams method with graded
meshes,
\emph{Numer. Algorithms},
\textbf{78} (2018), 1195--1216.
\url{https://doi.org/10.1007/s11075-017-0419-5}

\bibitem{zhangyang2025}
Z.~Zhang, X.~Yang,
Error estimation of $\alpha_p$-robust ADI difference scheme on graded
meshes for the three-dimensional nonlinear multiterm subdiffusion
equation with constant coefficients,
\emph{Comput. Appl. Math.},
\textbf{45} (2026), 187.
\url{https://doi.org/10.1007/s40314-025-03469-4}

\bibitem{yang2026}
X.~Yang, Y.~Shi, H.~Zhang, Z.~Zhang,
Analysis of a new time--space two-grid method for the two-dimensional
nonlinear nonlocal mobile/immobile transport model,
\emph{J. Sci. Comput.},
\textbf{107} (2026), 96.
\url{https://doi.org/10.1007/s10915-026-03314-8}

\bibitem{yang2022positivity}
X.~Yang, H.~Zhang, Q.~Zhang, G.~Yuan,
Simple positivity-preserving nonlinear finite volume scheme for
subdiffusion equations on general non-conforming distorted meshes,
\emph{Nonlinear Dyn.},
\textbf{108} (2022), 3859--3886.
\url{https://doi.org/10.1007/s11071-022-07399-2}

\bibitem{yang2024dmp}
X.~Yang, Z.~Zhang,
Analysis of a new NFV scheme preserving DMP for two-dimensional
sub-diffusion equation on distorted meshes,
\emph{J. Sci. Comput.},
\textbf{99} (2024), 80.
\url{https://doi.org/10.1007/s10915-024-02511-7}

\bibitem{NguyenJang2017}
T.~B.~Nguyen, B.~Jang,
A high-order predictor--corrector method for solving nonlinear
differential equations of fractional order,
\emph{Fract. Calc. Appl. Anal.},
\textbf{20} (2017), 447--476.
\url{https://doi.org/10.1515/fca-2017-0023}

\bibitem{SuZhou2022}
X.~Su, Y.~Zhou,
A fast high-order predictor--corrector method on graded meshes for
solving fractional differential equations,
\emph{Fractal Fract.},
\textbf{6} (2022), 516.
\url{https://doi.org/10.3390/fractalfract6090516}

\bibitem{ZhaoLiXu2019}
J.~Zhao, Y.~Li, Y.~Xu,
A kind of product integration scheme for solving fractional ordinary
differential equations,
\emph{Appl. Numer. Math.},
\textbf{136} (2019), 279--292.
\url{https://doi.org/10.1016/j.apnum.2018.10.014}

\bibitem{brun}
H.~Brunner,
Collocation Methods for Volterra Integral and Related Functional Differential Equations,
In: \emph{Cambridge Monographs on Applied and Computational Mathematics,}
Vol.~15, Cambridge University Press, Cambridge, 2004.
\url{https://doi.org/10.1017/CBO9780511543234}

\bibitem{unu1}
K.~Diethelm, A.~D.~Freed,
The FracPECE subroutine for the numerical solution of differential
equations of fractional order,
In: S.~Heinzel and T.~Plesser (Eds.),
\emph{Forschung und wissenschaftliches Rechnen 1998:
Beitr\"age zum Heinz-Billing-Preis 1998},
GWDG-Berichte, Vol.~52,
Gesellschaft f\"ur wissenschaftliche Datenverarbeitung,
G\"ottingen, 1999, 57--71.

\bibitem{doi2}
K.~Diethelm, N.~J.~Ford, A.~D.~Freed,
Detailed error analysis for a fractional Adams method,
\emph{Numer. Algorithms},
\textbf{36} (2004), 31--52.
\url{https://doi.org/10.1023/B:NUMA.0000027736.85078.be}

\bibitem{trei3}
L.~Galeone, R.~Garrappa,
Fractional Adams--Moulton methods,
\emph{Math. Comput. Simul.},
\textbf{79} (2008), 1358--1367.
\url{https://doi.org/10.1016/j.matcom.2008.03.008}

\bibitem{lilcode}
Marius-F.~Danca,
\emph{Implicit quadratic LIL solver for Caputo FDEs},
MATLAB Central File Exchange, 2026. Available from:
\url{https://www.mathworks.com/matlabcentral/fileexchange/183396-lil}
(accessed September 7, 2026).

\bibitem{lilnc}
Marius-F.~Danca,
\emph{Implicit quadratic LIL solver for non-commensurate Caputo FDEs},
MATLAB Central File Exchange, 2026. Available from:
\url{https://www.mathworks.com/matlabcentral/fileexchange/183478-lil_nc}
(accessed September 7, 2026).

\end{thebibliography}
\end{document}